\documentclass[11pt,reqno]{amsart}
\usepackage{mathrsfs}
\usepackage[hidelinks]{hyperref}
\makeatletter
\usepackage{amsfonts}
\usepackage{amsmath}
\usepackage{amssymb}
\usepackage{multicol}
\usepackage{cite}
\usepackage{epsfig}
\usepackage{color}
\usepackage{graphics}
\usepackage{graphicx}
\usepackage{epstopdf}

\allowdisplaybreaks

\numberwithin{equation}{section}

\newtheorem{theorem}{Theorem}[section]
\newtheorem{lemma}[theorem]{Lemma}
\newtheorem{corollary}[theorem]{Corollary}

\newtheorem{remark}[theorem]{Remark}
\newtheorem{proposition}[theorem]{Proposition}

\usepackage{xcolor}

\newcommand{\R}{\mathbb{R}}

\newcommand{\N}{\mathbb{N}}

\newcommand{\cuad}{{\sqcap\kern-.68em\sqcup}}

\renewcommand{\phi}{\varphi}

\newcommand{\cE}{{\mathcal E}}
\newcommand{\cF}{{\mathcal F}}
\newcommand{\cG}{{\mathcal G}}

\newcommand{\cI}{{\mathcal I}}

\newcommand{\cS}{{\mathcal S}}

\newcommand{\dist}{{\rm dist}}
\newcommand{\supp}{{\rm supp}}

\begin{document}

 \begin{center}
{\bf \large Existence and symmetry of solutions to
elliptic  equations \\[2mm]
involving the fractional-logarithmic Laplacian}

\bigskip
\medskip

{\small
Ying Wang\footnote{yingwang00@126.com}\qquad
Huyuan Chen\footnote{chenhuyuan@yeah.net}\qquad
Wanwan Wang\footnote{wwwang2014@yeah.net}

\bigskip

$^{1}$\,School of Information Management and Mathematics, Jiangxi University \\
of  Finance and Economics,  Nanchang, Jiangxi 330032,  P.R. China\\[10pt]

$^{2}$\,Center for Mathematics and Interdisciplinary Sciences, Fudan University, \\
Shanghai 200433,  P.R. China \\
and\\
Shanghai Institute for Mathematics and Interdisciplinary Sciences, \\
Shanghai 200433,  P.R. China \\[10pt]

$^{3}$\,School of Mathematics and Information Science, Nanchang Hangkong University, \\
Jiangxi, Nanchang 330063,  P.R. China
}
 \end{center}

\begin{abstract}
We study positive solutions of $(-\Delta)^{s+\ln}u=f(u)$ in a ball
$B_r\subset\R^n$ with zero exterior data, where $0<s<1$.
The kernel $K_{s+\ln}$ of the fractional-logarithmic Laplacian
changes sign at $R_*$ and attains its minimum at $R_{\rm m}>R_*$.
For $n\ge 2s$ and locally Lipschitz $f$, we prove that every positive
classical solution is radially symmetric and strictly decreasing in
the radial variable whenever $2r\le R_{\rm m}$.
To apply the method of moving planes, we subtract $K_{s+\ln}(2r)$
from the kernel on $(0,2r)$ and set it equal to zero beyond $2r$.
The modified kernel is nonnegative and nonincreasing, and the
additional constant term cancels upon reflection.
We then build an Aleksandrov--Bakelman--Pucci estimate on sets of
small diameter with an explicit exterior tail term arising from
the negative part of the kernel.
For $n>2s$, we use compactness at the fractional Sobolev exponent
$2_s^*=2n/(n-2s)$ to construct positive classical solutions on
sufficiently small balls under suitable superlinear growth assumptions
on $f$. In particular, the existence result covers the pure critical
power $f(t)=t^{2_s^*-1}$.

\end{abstract}
\makeatletter\@setabstract\makeatother

\medskip

{\footnotesize

 \textbf{Keywords:} Fractional-logarithmic Laplacian; Existence; Radial Symmetry.

 \textbf{MSC2010:} 35R11;  35B06; 35A01.
}

\bigskip


\setcounter{equation}{0}

 \section{Introduction }
Our purpose of this paper is to study the existence and  radial  symmetry  of positive solutions to
semilinear elliptic equations involving the fractional-logarithmic  Laplacian
\begin{equation}\label{eq 1}
\left\{ \arraycolsep=1pt
\begin{array}{lll}
 (-\Delta)^{s+\ln} u=f(u)\ \ \ \ &
{\rm in} \quad B_r,\\[2mm]
\ \ u=0\quad & {\rm in}\quad B_r^c,
\end{array}
\right.
\end{equation}
where $s\in(0,1)$, $B_r$ denotes the ball centered at the origin with radius $r>0$ in $\R^n$ with $n\in\N$,
 $f:[0,\infty)\to\R$ and satisfies some extra conditions.
 The fractional-logarithmic Laplacian  $(-\Delta)^{s+\ln}$ is defined that  for $u\in C_c^2(\R^n)$,
\[
 (-\Delta)^{s+\ln}u
 =\left.\frac{d}{dt}(-\Delta)^tu\right|_{t=s},
 \qquad \
 \widehat{(-\Delta)^{s+\ln}u}(\xi)
 =|\xi|^{2s}\ln|\xi|^2\,\widehat u(\xi),
\]
where $\widehat u$ denotes the unitary Fourier transform
and the multiplier is set equal to zero at $\xi=0$. The authors in \cite{ChenChenHauer2026} provided  the singular integral representation
\[
 (-\Delta)^{s+\ln}u(x)
 ={\rm p.v.} \int_{\R^n}
 (u(x)-u(y))K_{s+\ln}(|x-y|)\,dy,
\]
where for $\tau>0$,
\[
 K_{s+\ln}(\tau)=c_{n,s}(b_{n,s}-2\ln \tau)\tau^{-n-2s}
\]
with $$c_{n,s}=\frac{4^s s\Gamma(n/2+s)}{\pi^{n/2}\Gamma(1-s)},\qquad b_{n,s}=\partial_s\ln c_{n,s}.$$
Here $\Gamma$ denotes the gamma function, and the principal
value is  the limit
of the integral over  $\R^n\setminus B_\epsilon(x)$ with
$\epsilon \to0^+$. Unlike the fractional Laplacian,
$(-\Delta)^{s+\ln}$ is not homogeneous under dilations,
and its integral kernel $K_{s+\ln}$ changes sign.

When $s=0$, it reduces to the logarithmic Laplacian $(-\Delta)^{\ln}$, arise by differentiating $(-\Delta)^t$
with respect to $t$ at $0^+$ and its Fourier symbol is $\ln|\xi|^2$.  Chen and Weth \cite{CW19} derived the singular integral representation of $(-\Delta)^{\ln}$ and proved that the basic properties of  {Dirichlet} eigenvalues  on a bounded Lipschitz domain and we refer to \cite{FJW22,LW21,HS22,CV23,CV24} on linear or nonlinear problem with Logarithmic Laplacian and to \cite{Chen2026potential,CCHua26} on fractional-logarithmic problems.

 The method of  moving planes starts by Serrin \cite{Ser71} and Gidas, Ni and
Nirenberg \cite{GNN79}, by comparing a solution with its reflection
across a family of parallel hyperplanes.  {Later on}, Berestycki and Nirenberg
\cite{BN91} used a maximum principle in narrow domains to initiate
and continue this comparison.
For the fractional semilinear problems in whole space, Chen, Li and Ou \cite{CLO06} applied the method of moving planes  for an equation in integral form expressed by the fundamental solutions, while Cabr\'e and Tan
\cite{CT10} used harmonic extension for the spectral square root of the
Dirichlet Laplacian. Under the zero exterior data, the operator $(-\Delta)^s$ at a point in the cap also depends on values across the plane, where the reflected difference has the opposite sign. Felmer and Wang \cite{FW14} set the reflected difference equal to zero except where it is negative in the cap. Applying an Aleksandrov--Bakelman--Pucci (ABP) estimate
to this truncation, they obtained a maximum principle on sets of
small measure and proved that positive solutions in a ball are radially
symmetric and strictly decreasing in the radial variable for locally Lipschitz nonlinearities.  Jarohs and Weth \cite{JW16} developed maximum principles for antisymmetric weak supersolutions of more general nonlocal equations. Working directly with the singular integral for $(-\Delta)^s$,
Chen, Li and Li \cite{CLL17} established a strong maximum principle for antisymmetric functions and a narrow region principle. We refer to more  radial symmetry via moving planes \cite{ZN21}.

The key comparison for the fractional Laplacian is
\[
 |x-y|^{-n-2s}>|x-y^\lambda|^{-n-2s},
 \qquad{\rm for }\ \ x,y\in H_\lambda,\ x\ne y,
\]
where $H_\lambda$ is an open half-space and $y^\lambda$ is the reflection
of $y$ across its boundary.
For $(-\Delta)^{s+\ln}$, the kernel $K_{s+\ln}$ changes sign and is
not globally decreasing. This is main difficulties to apply the method of moving planes for  {semilinear} equation with fractional-logarithmic {Laplacian}.

Our first theorem on radial symmetry and
monotonicity properties for positive solutions of equation (\ref{eq 1}) states as following.
\begin{theorem}\label{th 2}
 Assume that $n\geq 2s$, $f:[0,\infty)\to\R$ is locally Lipschitz continuous,
 and that the radius satisfies
 \begin{equation}\label{sym:radius}
 0<r\le R_0:=\frac12\exp\Big(\frac{b_{n,s}}2+\frac1{n+2s}\Big).
 \end{equation}
 If $u\in L^\infty(\R^n)\cap C(\R^n)
 \cap C_{\rm loc}^{2s+ }(B_r)$  is a positive classical solution of
 \eqref{eq 1}, then $u$ is radially symmetric about the origin.
 More precisely, $u(x)=U(|x|)$ and $U(t_1)>U(t_2)$ for all
 $0\le t_1<t_2<r$.
\end{theorem}

The two relevant length scales are
\[
 R_*=\exp(b_{n,s}/2),\qquad
 R_{\rm m}=\exp\!\left(\frac{b_{n,s}}2+\frac1{n+2s}\right)=2R_0 .
\]
The kernel vanishes at $R_*$ and attains its minimum at $R_{\rm m}$.
Under \eqref{sym:radius}, subtracting $K_{s+\ln}(2r)$ on $(0,2r)$
and setting the kernel to zero beyond $2r$ gives a nonnegative,
nonincreasing kernel. The resulting equation contains a linear term
and a spatial constant. The constant cancels upon reflection.
Section~\ref{sec:symmetry} proves the required antisymmetric maximum
principles directly for this modified kernel.

We employ the method of moving planes to obtain the radial symmetry and decreasing along $r=|x|$.
 Since the kernel $K_{s+\ln}$
is no longer positive and decreasing along $r=|x|$, we need the restriction (\ref{sym:radius}) to do the modification
such that the procedure of moving plane could be applied.  So (\ref{sym:radius}) is a technical sufficient condition coming from the moving-plane argument,
rather than an intrinsic requirement on the solution.  A direct differentiation of
\[
K_{s+\ln}(\rho)=c_{n,s}(b_{n,s}-2\ln\rho)\rho^{-n-2s}
\]
gives
\[
K'_{s+\ln}(\rho)
=-c_{n,s}\rho^{-n-2s-1}
\bigl[2+(n+2s)(b_{n,s}-2\ln\rho)\bigr],
\]
so \(K_{s+\ln}\) is strictly decreasing on \((0, {R_{\rm m}})\) and loses
monotonicity beyond \({R_{\rm m}}\). In our moving-plane proof, we introduce the
modified kernel
\[
J_r(\rho)=
\begin{cases}
K_{s+\ln}(\rho)-K_{s+\ln}(2r),&\ \ 0<\rho<2r,\\
0,&\ \ \rho\ge 2r.
\end{cases}
\]
For \(J_r\) to be nonnegative and nonincreasing, and strictly positive and
strictly decreasing on \((0,2r)\), it is sufficient to impose \(2r\le {R_{\rm m}}\),
which is exactly the displayed radius restriction. The monotonicity of
\(J_r\)   is the key inequality in the reflected-kernel comparison, the
truncated antisymmetric maximum principle, and the moving-plane argument.
Thus the restriction could also  be viewed as the natural radius threshold for
the present method.

To obtain the
truncated antisymmetric maximum principle,  the ABP estimate is  an important tool   under the Lipschitz continuity of nonlinearity $f$.  In the following,  we establish an ABP  estimate for the
fractional-logarithmic Laplacian that explicitly takes account of
the negative part of its kernel.

Let
\[
 \begin{gathered}
 k_-=\int_{\R^n}K_{s+\ln}^-(z)\,dz,\qquad
 \Lambda(d)=2\ln\frac{R_*}{2d}\quad{\rm for}\ \, d\in(0,\frac12R_*),
 \end{gathered}
\]
where $a^{\pm}=\max(\pm a,0)$.
The support of $K_{s+\ln}^+$ is contained in $\overline{B_{R_*}}$
and $K_{s+\ln}^-=0$ on $B_{R_*}$. In particular, $0<k_-<+\infty$.

For a bounded function $w$ nonnegative on $\Omega^c$, define
the exterior negative-kernel tail by
\[
 T_w(x)=\int_{\Omega^c}w^+(y)K_{s+\ln}^-(x-y)\,dy,\quad x\in\Omega .
\]
It is finite, nonnegative, and bounded by $k_-\|w^+\|_\infty$.

\begin{proposition}\label{teo abp}
Suppose that $n\geq 2s$,    $\Omega\subset\R^n$ is a
nonempty bounded open set of diameter $d$. Let
\(
 w\in L^\infty(\R^n)\cap C(\R^n)
       \cap C_{\rm loc}^{2s+}(\Omega)
\)
  verify
\begin{equation}\label{abp 1}
 \begin{cases}
 -(-\Delta)^{s+\ln}w\leq h\ \  &{\rm a.e. \ in } \ \ \ \Omega,\\[1mm]
\qquad\qquad \   w\geq0 \ \ &{\rm in }\ \ \ \R^n\setminus\Omega,
 \end{cases}
\end{equation}
where $h\in L^\infty(\Omega)$.

Then there exist   $d_0\in(0,R_*/(2e))$ and $C>0$ depending only on $n,s$ such that for $d\in(0,d_0)$
\begin{equation}\label{abp-0}
 \|w^-\|_{L^\infty(\Omega)}
 \leq \frac{C}{\Lambda(d)}|\Omega|^{s/n}
            \|(h+T_w)^+\|_{L^{n/s}(\Omega)},
\end{equation}
In particular, it holds that
\begin{equation}\label{abp}
 \|w^-\|_{L^\infty(\Omega)}
 \leq \frac{Cd^s}{\Lambda(d)}
        \|(h+T_w)^+\|_{L^\infty(\Omega)}^{1-s}\|(h+T_w)^+\|_{L^n(\Omega)}^s.
\end{equation}

\end{proposition}

We remark that if $T_w=0$ a.e. in $\Omega$,  then $(h+T_w)^+=h^+$. This is the case, for instance, when
$w=0$ in $\Omega^c$, or when $w$ is supported in a set $D$
containing $\Omega$ and satisfying $\operatorname{diam}D\leq R_*$.
The estimate \eqref{abp} then holds with $h^+$ in place of $(h+T_w)^+$.
No connectedness or boundary regularity of $\Omega$ is required.

We  {highlight} that no connectedness or boundary smoothness of $\Omega$ is needed in our ABP estimate.

Finally, we focus on the existence of weak solution of (\ref{eq 1}) and its regularity.
Let $\Omega$ be a bounded Lipschitz domain in $\R^n$,
 \begin{equation}\label{energy:positive-norm}
\|u\|_{s+\ln} = \sqrt{  {\frac12}\iint_{\R^n\times\R^n}
                   (u(x)-u(y))^2  K_{s+\ln}^+(x-y)\,dx\,dy}
\end{equation}
 and
\[
 H^{s+\ln}_0(\Omega):=\{v\in L^2(\R^n):v=0\text{ a.e. in } \Omega^c,\
 \|v\|_{s+\ln}<+\infty\}
\]
which is Hilbert space with the inner product
$$\langle v,u\rangle_{s+\ln}= {\frac12}\iint_{\R^n\times\R^n} (v(x)-v(y)) (u(x)-u(y))  K_{s+\ln}^+(x-y)\,dx\,dy$$

Here we say $u\in  H^{s+\ln}_0(B_r)$ is a weak solution of (\ref{eq 1}) if
\begin{equation}\label{energ-1}
\cE_{s+\ln} (u,\phi)=\int_{B_r}f(u)\phi dx\quad {\rm for}\ \, \forall  \phi\in H^{s+\ln}_0(B_r),
  \end{equation}
  where
$$\cE_{s+\ln} (u,\phi)= {\frac12}\iint_{\R^n\times\R^n}  (u(x)-u(y)) (\phi(x)-\phi(y)) K_{s+\ln}(x-y)\,dx\,dy. $$

In the recent years, the weak solution of fractional semilinear problem
has  {been considered} extensively. Particularly, the semilinear equations takes the form
\[
 (-\Delta)^s v=\lambda v+|v|^{p-1}v\quad\text{in }\ \Omega,
 \qquad v=0\quad\text{in }\ \R^n\setminus\Omega .
\]
where $\Omega$ be a bounded Lipschitz domain. For $\lambda=0$ and $1<p<2_s^*-1$, the mountain-pass argument of
Servadei and Valdinoci \cite[Theorem~2]{SV12} gives a nontrivial weak solution.
At $p=2_s^*-1$, their fractional Brezis--Nirenberg theorem \cite[Theorem~4]{SV15} yields a nontrivial weak solution when $n\ge4s$ and $0<\lambda<\lambda_{1,s}(\Omega)$, the first Dirichlet eigenvalue
being denoted by $\lambda_{1,s}(\Omega)$. For $\lambda=0$ and
$p\ge2_s^*-1$, the Pohozaev identity of Ros-Oton and Serra \cite[Corollary~1.3]{ROS14} rules out positive bounded solutions on bounded star-shaped $C^{1,1}$ domains.

In the critical case,   the logarithmic factor in the symbol restores compactness of the Sobolev embedding  at $2_s^*:=\frac{2n}{n-2s}$ . In particular, Theorem~\ref{th 1} below
applies to the pure critical power $f(t)=t^{2_s^*-1}$ on small balls.

Return to (\ref{eq 1}),  we propose the following  assumptions for the existence, :
\begin{itemize}
\item[$(\cF_1)$] Function $f$ is locally Lipschitz continuous,  $f(0)=0$,   there exist $C_f>0$ and   $p\in(1,2_s^*-1]$ such that
\begin{equation}\label{con-1}
 0\leq f(t) \leq C_f(t+t^p)\quad{\rm for}\ \, t>0.
\end{equation}

\item[$(\cF_{21})$]   there exist $T>0$ and $\mu>2$ such that
\begin{equation}\label{con-2}
 0<\mu F(t)\leq t f(t) \quad{\rm for}\ \, t\geq T,
\end{equation}
where $F(t)=\int_0^t f(a)\,da$;\\
\item[$(\cF_{22})$]  the function $t\mapsto f(t)/t$ is nondecreasing on
$(0,+\infty)$, and
\begin{equation}\label{con-3}
 \lim_{t\to+\infty}\frac{f(t)}t=+\infty.
\end{equation}
\end{itemize}

\begin{theorem}\label{th 1}
Assume that $n>2s$,  the function $f$ satisfies  $(\cF_1)$ and either $(\cF_{21})$ or $(\cF_{22})$.
 Then there exists  $r_0=r_0(n,s,C_f)>0$ such that for every $r\in(0,r_0)$,
problem \eqref{eq 1} admits a nontrivial nonnegative energy
solution $u\in H^{s+\ln}_0(B_r)$.

Moreover,   $u>0$ in $B_r$,
$u\in C^{2s+ }_{\rm loc}(B_r)\cap C(\R^n)$  verifies \eqref{eq 1} pointwise in the principal-value sense.

\end{theorem}

We remark that
  under \eqref{con-1}, existence of nontrivial nonnegative
energy solutions for arbitrarily small $r>0$ implies
$\sup_{t>0}f(t)/t=+\infty$. The condition at infinity in $(\cF_{22})$ is necessary within the class
of nonlinearities satisfying $(\cF_1)$ with $f(t)/t$ nondecreasing.
Indeed, testing with $u$ and using the Rayleigh bound in Section 5 gives
\[
 \sup_{t>0}\frac{f(t)}t
 \ge \frac{\int_{B_r}f(u)u\,dx}{\|u\|_2^2}
 \ge \lambda_{s+\ln,1}(B_r)\to+\infty
 \quad\text{as }r\to0^+
\]
along any sequence of radii admitting nontrivial nonnegative weak solutions. Very recently, 
sharp boundary regularity and Pohozaev identity for the fractional-logarithmic Laplacian were built in \cite{CC26-1} and \cite{CC26-2} respectively
and the nonexistence could be derived by Pohozaev identity in the supercritical when the domain is small and  star shape.  

\smallskip

The paper is organized as follows.  
Section~\ref{sec:pre} shows how the negative part of the kernel
gives rise to a zeroth-order term on small balls.
In Section~\ref{sec:abp} we combine a scaled Sobolev inequality with
a level-set iteration to prove Proposition~\ref{teo abp}.
In Section~\ref{sec:symmetry} we establish antisymmetric maximum
principles for the modified kernel and prove Theorem~\ref{th 2}
by the method of moving planes.
In Section~\ref{sec:existence} we prove Theorem~\ref{th 1}.
A mountain-pass argument yields a nontrivial nonnegative energy
solution. We then establish its strict positivity and interior
regularity and use a half-space barrier to derive the boundary
estimate $u(x)\le C(r-|x|)^s$.

 \setcounter{equation}{0}
\section{Preliminary }\label{sec:pre}
 Let $2_s^*=2n/(n-2s)$, $L^p_0(\Omega)$ be the set of functions $u\in L^p(\R^n)$, which   vanishes a.e. on $\Omega^c$ for $p\in[1,\infty]$; $C_{\rm loc}^{2s+ } $ means that  $C_{\rm loc}^{2s+\varepsilon}$ for some
 $\varepsilon>0$ and    $2s+\varepsilon$ is always assumed not to be an integer.
For   $v\in C_{\rm loc}^{2s+}(D)\cap L^\infty(\R^n)$, define
$\delta_z^2v(x)=2v(x)-v(x+z)-v(x-z)$, then on any $D'\Subset D$,
 we have
\[
 \sup_{x\in D'}|\delta_z^2v(x)|\le C_{D'}|z|^{2s+\varepsilon}
 \ \ {\rm for}\ z\in D',\qquad
 \int_0^1 t^{\varepsilon-1}(1+|\ln t|)\,dt<+\infty .
\]
Consequently $(-\Delta)^{s+\ln}v(x)=\frac12\int_{\R^n}\delta_z^2v(x)K_{s+\ln}(z)\,dz$ is well defined for $x\in D'$.

Set
$$K_{s+\ln}(|z|)=K_{s+\ln}(z)\quad\text{ for $z\in\R^n$.}   $$
For the fractional-logarithmic Laplacian, the kernel
\[
K_{s+\ln}(\tau)=c_{n,s}(b_{n,s}-2\ln\tau)\tau^{-n-2s}
\]
changes sign at \(R_*=\exp(b_{n,s}/2)\) and attains its minimum at \( {R_{\rm m}}\) by solving the equation
\[
 K_{s+\ln}'(\rho)=-c_{n,s}\rho^{- {(n+2s)}-1}
          [2+{(n+2s)}(b_{n,s}-2\ln\rho)]=0.
\]

Hence
\[
K_{s+\ln}=K_{s+\ln}^{+}-K_{s+\ln}^{-},
\]
where $a^{\pm}=\max\{\pm a, 0\}$.
Moreover, direct computations show that
\[
 k_-=2c_{n,s}|\mathbb S^{n-1}|\int_{R_*}^\infty
       \rho^{-1-2s}\ln(\rho/R_*)\,d\rho
 =\frac{c_{n,s}|\mathbb S^{n-1}|}{2s^2}R_*^{-2s}.
\]

If $2r<R_*$ and $v,w\in H^{s+\ln}_0(B_r)$, the support condition gives
\begin{equation}\label{exist:split}
 \mathcal E_{s+\ln}(v,w)= \mathcal E_{s+\ln}^+(v,w)-k_-\int_{B_r}vw\,dx.
\end{equation}
Here the forms associated with $K_{s+\ln}^\pm$ are
\[
 \cE_{s+\ln}^\pm(v,w)=\frac12\iint_{\R^n\times\R^n}
 (v(x)-v(y))(w(x)-w(y))K_{s+\ln}^\pm(x-y)\,dx\,dy .
\]
Indeed, $K_{s+\ln}^-(x-y)=0$ for $x,y\in B_r$, and hence
\begin{align*}
 \cE_{s+\ln}^-(v,w)
 &=\left(\int_{\R^n}K_{s+\ln}^-(z)\,dz\right)\int_{B_r}vw\,dx
 -\int_{B_r}\int_{B_r}v(x)w(y)K_{s+\ln}^-(x-y)\,dy\,dx\\
 &=k_-\int_{B_r}vw\,dx .
\end{align*}

\bigskip

 \setcounter{equation}{0}
\section{ABP estimates}\label{sec:abp}

Guillen-Schwab in \cite{GS12} (also see \cite{CS09}) showed the classical  Aleksandrov--Bakelman--Pucci (short for ABP) estimate for the fractional Laplacian, which is built on two structural properties of the fractional Laplacian: its kernel is globally nonnegative and homogeneous. The main point is to use a concave envelope, the contact set \(\{u=\Gamma\}\), the gradient-map measure comparison, and the bad-ring argument; on the contact set, contributions from all scales have a definite sign and cannot cancel. For the fractional-logarithmic Laplacian, the kernel
\[
K_{s+\ln}(\tau)=c_{n,s}(b_{n,s}-2\ln\tau)\tau^{-n-2s}
\]
changes sign at \(R_*=\exp(b_{n,s}/2)\). Hence
\[
K_{s+\ln}=K_{s+\ln}^{+}-K_{s+\ln}^{-},
\]
and the positive and negative parts may cancel on the contact set; consequently the concave-envelope, contact-set/gradient-map, bad-ring machinery cannot be transferred unchanged. In addition, the negative part produces not only the exterior tail \(T_w\)  but also an interior zeroth-order term
\(
k_-u(x),
\)
which has no counterpart in the classical fractional ABP estimate and must be absorbed by a small-diameter condition. The lack of homogeneity also replaces the pure scaling argument by an explicit factor
\(
\Lambda(d)=2\ln\frac{R_*}{2d}.
\)

Thus our method is not a modification of the classical fractional ABP proof but an alternative route adapted to the signed kernel: we test the positive-kernel operator on the truncations
\[
v_\ell=(u-\ell)^+,
\]
use the scaled fractional Sobolev inequality and a level-set iteration to obtain the decay of the superlevel sets, and finally absorb the negative-kernel zeroth-order term \(k_-M\) by the smallness of the diameter. In short, the classical fractional method fails at the contact-set/sign-control step because of the sign-changing kernel, while the present proof replaces that geometric step by a positive-kernel energy estimate, an explicit level-set iteration, and a small-domain absorption argument.

To this end, we provide a scaled Sobolev inequality:
\begin{lemma}\label{lm 2.1}
Let $n\geq 2s$,
$\Omega\subset\R^n$ be a
nonempty bounded open set of diameter $d\in(0,\frac12R_*)$.

Then  there exists $c>0$ independent of $\Omega$ such that  for any $v\in L^2_0(\Omega)$
\begin{equation}\label{abp:sob}
 \cE_{s+\ln}^+(v,v)\geq
 \begin{cases}
c\,\Lambda(d)\|v\|_{L^{2^*_s}(\Omega)}^2,\quad &n>2s,\\[2mm]
c\,\Lambda(d)\,  \big|\{z\in\Omega: v(z)\not=0\}\big|^{{-\frac12}} \|v\|_{L^{4}(\Omega)}^2 ,&n=2s .
 \end{cases}
\end{equation}

\end{lemma}
\begin{proof} The inequality (\ref{abp:sob}) is automatic if the energy is infinite.

For $E\subset \R^n$, denote
\[
 \cE_s^{E}(v,v)=\frac12\int_{\R^n}\int_{\R^n}
        \frac{|v(x+z)-v(x)|^2}{|z|^{n+2s}}1_{E}(z)\,dx\,dz.
\]
Write  $\cE_s=\cE_s^{\R^n}$.

  If $|z|>d$, the translates of $\Omega$ cannot
overlap, so
\[
 \int_{\R^n}|v(x+z)-v(x)|^2\,dx=2\|v\|_2^2.
\]
Let
$$A_{d,1}=\{|z|>2d\},\quad  A_{d,2}=\{d<|z|\leq 2d\}\quad{\rm and}\quad A_{d,3}=\{|z|\leq 2d\}.$$
 Integrating in polar coordinates, we get that
\[
 \begin{split}
 \cE_s^{A_{d,1}}(v,v)&=\frac{|\mathbb S^{n-1}|}{2s}
                   (2d)^{-2s}\|v\|_2^2,\\
 \cE_s^{A_{d,2}}(v,v)
 &=\frac{|\mathbb S^{n-1}|}{2s}
          (d^{-2s}-(2d)^{-2s})\|v\|_2^2 .
 \end{split}
\]
Thus
\[
 \cE_s(v,v)\leq \frac{1}{1-2^{-2s}}\,\cE_s^{A_{d,3}}(v,v).
\]
For $0<|z|\leq2d$ we have
\[
  K_{s+\ln}^+(z)=c_{n,s}|z|^{-n-2s}(b_{n,s}-2\ln|z|)
 \geq c_{n,s}\Lambda(d)|z|^{-n-2s}.
\]
It follows that
\begin{equation}\label{bound-1}
 \cE_{s+\ln}^+ (v,v)\geq c_{n,s}(1-2^{-2s})\Lambda(d) \cE_s(v,v).
\end{equation}
Therefore, \eqref{abp:sob} follows by the   fractional Sobolev inequality for $n>2s$
(see \cite[Theorem 6.5]{DiNezza2012}),
$$\|v\|_{\frac{2n}{n-2s}}^2\leq C(n,s)\cE_s(v,v),$$
and \eqref{bound-1}.

For $n=2s$, apply the same inequality at order $s/2$. Plancherel's
identity, Cauchy--Schwarz and H\"older's inequality yield
\begin{align*}
 \|v\|_4^2
 &\le C\int_{\R^n}|\xi|^s|\widehat v(\xi)|^2\,d\xi
 \le C\cE_s(v,v)^{1/2}\|v\|_2 \le C\cE_s(v,v)^{1/2}|\{z\in\Omega: v(z)\not=0\}|^{1/4}\|v\|_4 .
\end{align*}
Here $\cE_s(v,v)<\infty$ by \eqref{bound-1}, so $v\in H^s(\R^n)$.
Dividing by $\|v\|_4>0$ and squaring gives
$\cE_s(v,v)\ge c|A|^{-1/2}\|v\|_4^2$.

All constants in this argument depend only on $n,s$.
\end{proof}

 Now we are in a position to show our ABP estimates.\medskip

\begin{proof}[Proof of Proposition \ref{teo abp}]
\noindent {\it Step 1. Reduction to the positive kernel.}
Let
$$u=w^-\quad {\rm in}\ \, \R^n, \qquad   M=\|u\|_{L^\infty(\Omega)}.$$ Then $u=0$ on $\Omega^c$,
and $u\geq0$ in $\R^n$.

If $M=0$, then we are done. Next we assume $M>0$ and $d<\frac{R_*}{2}$.\smallskip

Note that  at any $x\in\Omega$ with $u(x)>0$, $w^+(x)=0$.
As $w$ is continuous, $w^+$ vanishes in a neighborhood of $x$.
Consequently,
\[
(-\Delta)^{s+\ln} w(x)=-(-\Delta)^{s+\ln}u(x)+\int_{\R^n}w^+(y)K(|x-y|)\,dy .
\]
The inequality in \eqref{abp 1} and the kernel decomposition
give, a.e. in $\{u>0\}$,
\begin{align*}
(-\Delta)^{s+\ln} u(x)&\leq h(x)+\int_{\R^n}w^+(y)K_{s+\ln}^-(x-y)\,dy
         \\& =h(x)+T_w(x)
       \\&  \leq  (h(x)+T_w(x))^+= g(x).
\end{align*}
Here the equality follows because $d<R_*$ and hence
$K_{s+\ln}^-(x-y)=0$ if $x,y\in\Omega$.
Let
\[
(-\Delta)^{s+\ln}_{\pm}v(x)={\rm p.v.}\int_{\R^n}(v(x)-v(y))K_{s+\ln}^{\pm} (x-y)\,dy .
\]
Note that for $x\in \{u>0\}\subset \Omega$,
\begin{align*}(-\Delta)^{s+\ln}_{-}u(x)=k_-u(x)-\int_{\R^n}u(y)K_{s+\ln}^-(x-y)dy\leq k_-u(x)
\end{align*}
where $k_-=\int_{\R^n}K_{s+\ln}^-(z)dz\in(0,+\infty)$.
Thus, we have that for $x\in \{u>0\}$,
\begin{equation}\label{2.1-1}
\begin{array}{lll}
(-\Delta)^{s+\ln}_{+}u(x)&=(-\Delta)^{s+\ln}u(x)+(-\Delta)^{s+\ln}_{-}u(x)\leq g(x)+ku(x)\\[1mm]
&\leq g(x)+k_-M
\\[1mm]&=:H(x)
 \end{array}
\end{equation}
We remark that  the negative kernel $K_{s+\ln}^-$ contributes not only the
exterior tail but also the zeroth-order term $k_-u$.

To absorb this term $k_-M$,  we need to use  the smallness of the diameter.

\smallskip

\noindent\textit{Step 2.  Testing with level truncations.}
For $\ell>0$ define
$$A_\ell=\{x\in\Omega:u(x)>\ell\}\quad {\rm and} \quad v_\ell=(u-\ell)^+.$$
 Since $u$ is continuous and zero on
$\Omega^c$, $v_\ell$ has compact support in $\Omega$,
contained in $\{u\geq\ell\}$, and is bounded.
In a neighborhood of this support $u=-w$; the assumed local
regularity ensures convergence of the principal value,
uniformly on $\operatorname{supp}v_\ell$.
More precisely, by decreasing $\varepsilon$ if needed we may
assume $2s+\varepsilon<2$ and $2s+\varepsilon\ne1$.
The symmetrized second difference of $u$ near this compact
support is $O(|z|^{2s+\varepsilon})$ uniformly, and
\[
 \int_0^1\rho^{\varepsilon-1}(1+|\ln\rho|)\,d\rho<+\infty .
\]

For $\delta>0$ use the finite-mass nonnegative kernel
$$(-\Delta)^{s+\ln}_{+,\delta}{u(x)}=\int_{\R^n}(u(x)-u(y)) K_{s+\ln}^+(x-y) \mathbf{1}_{\{|x-y|>\delta\}}dy. $$ Fubini's theorem and
the evenness of $K_{s+\ln}^+(x-y) \mathbf{1}_{\{|x-y|>\delta\}}$ give
 \begin{align*}
 \int_{\R^n} v_\ell(x) (-\Delta)^{s+\ln}_{+,\delta} u(x)\,dx
 &=\frac12\iint_{\R^n\times\R^n}(u(x)-u(y))(v_\ell(x)-v_\ell(y))K_{s+\ln}^+(x-y) \mathbf{1}_{\{|x-y|>\delta\}}\,dx\,dy
 \\& \geq \frac12\iint_{\R^n\times\R^n} (v_\ell(x)-v_\ell(y))^2K_{s+\ln}^+(x-y) \mathbf{1}_{\{|x-y|>\delta\}}\,dx\,dy,
 \end{align*}
where we used the facts that  $(u(x)-u(y))(v_\ell(x)-v_\ell(y))\geq 0$ and
\[
 (a-b)((a-\ell)^+-(b-\ell)^+)
 \geq |(a-\ell)^+-(b-\ell)^+|^2 .
\]
By the monotone convergence on the right
and uniform convergence of the principal value on the compact
support on the left,  passing to the limit as $\delta\to0^+$  yields
\begin{equation}\label{abp:test}
 \cE_{s+\ln}^+(v_\ell,v_\ell)
 \leq\int_{A_\ell}v_\ell (-\Delta)^{s+\ln}_+ u\,dx
 \leq\int_{A_\ell}H v_\ell\,dx.
\end{equation}
where the last inequality used (\ref{2.1-1}). \smallskip

 \noindent\textit{Step 3. Level-set iteration.}
 Let
\[
 q= \begin{cases}
2^*_s\quad &{\rm for}\ \, n>2s,\\[1mm]
 4&{\rm for}\ \, n=2s .
 \end{cases} \qquad \alpha= \begin{cases}
0\quad &{\rm for}\ \, n>2s,\\[1mm]
\frac12&{\rm for}\ \, n=2s .
 \end{cases}
\]
Combining \eqref{abp:sob} and \eqref{abp:test} yields
\[
 c\Lambda(d)|A_\ell|^{-\alpha}\|v_\ell\|_q^2
 \le\|H\|_m\|v_\ell\|_{m'}
 \le\|H\|_m|A_\ell|^{1/m'-1/q}\|v_\ell\|_q,
\]
where $m=n/s$, $m'=n/(n-s)$.

In both cases $\alpha+1/m'-1/q=1/q+s/n$. For $b>\ell>0$,
$v_\ell\ge b-\ell$ on $A_b$, whence
\begin{equation}\label{abp:levels}
 (b-\ell)|A_b|^{1/q}\le B|A_\ell|^{1/q+s/n},
 \qquad B=\frac{C_1}{\Lambda(d)}\|H\|_{L^{n/s}(\Omega)} .
\end{equation}
This also holds if $|A_\ell|=0$. If $B=0$, then $M=0$.
Otherwise put
\[
 \gamma=\frac{qs}{n},\qquad \nu=\frac q\gamma=\frac ns,\qquad
 D=2^{1+1/\gamma}B|\Omega|^{\gamma/q}.
\]
For $\ell_0>0$ set $\ell_j=\ell_0+D(1-2^{-j})$ and $Y_j=|A_{\ell_j}|$.
Since $\ell_{j+1}-\ell_j=D2^{-j-1}$, \eqref{abp:levels} yields
\begin{equation}\label{abp:iteration}
 Y_{j+1}\le \left(\frac{2^{j+1}B}{D}\right)^q Y_j^{1+\gamma}.
\end{equation}

We claim that
\begin{equation}\label{abp:induction}
 Y_j\leq |\Omega|\,2^{-\nu j},
 \qquad j=0,1,2,\dots .
\end{equation}
The case $j=0$ is immediate because $Y_0=|A_{\ell_0}|\leq|\Omega|$.
Assume \eqref{abp:induction} holds for some $j$. By
\eqref{abp:iteration},
\[
 Y_{j+1}
 \leq \left(\frac{2^{j+1}B}{D}\right)^q
       \bigl(|\Omega|2^{-\nu j}\bigr)^{1+\gamma}.
\]
Using $D=2^{1+1/\gamma}B|\Omega|^{\gamma/q}$, we have
\[
 \left(\frac{2^{j+1}B}{D}\right)^q
 =2^{q(j+1)}
  2^{-q(1+1/\gamma)}
  |\Omega|^{-\gamma}
 =2^{qj-q/\gamma}|\Omega|^{-\gamma}
 =2^{qj-\nu}|\Omega|^{-\gamma},
\]
where we used $q/\gamma=\nu$. Since $\nu\gamma=q$, it follows that
\[
\begin{aligned}
 Y_{j+1}
 &\leq 2^{qj-\nu}|\Omega|^{-\gamma}
       |\Omega|^{1+\gamma}
       2^{-\nu(1+\gamma)j}\\
 &=|\Omega|\,
   2^{qj-\nu-\nu j-\nu\gamma j}\\
 &=|\Omega|\,
   2^{qj-\nu-\nu j-qj}\\
 &=|\Omega|\,2^{-\nu(j+1)}.
\end{aligned}
\]
Thus \eqref{abp:induction} holds for all $j$.

Letting $j\to+\infty$, we obtain
\[
 |A_{\ell_j}|=Y_j\leq|\Omega|2^{-\nu j}\longrightarrow0.
\]
Since $\ell_j\uparrow\ell_0+D$ and $A_{\ell_j}$ is decreasing,
\[
 \{u>\ell_0+D\}\subset\bigcap_{j=0}^{\infty}A_{\ell_j},
\]
and the intersection has measure zero. Hence
\[
 |A_{\ell_0+D}|=0,
\]
so, by continuity,
\[
 M=\|u\|_{L^\infty(\Omega)}\leq \ell_0+D.
\]
Letting $\ell_0\downarrow0$ gives
\[
 M\leq D
 =2^{1+1/\gamma}B|\Omega|^{\gamma/q}
 =\frac{C_2}{\Lambda(d)}
  |\Omega|^{s/n}
  \|H\|_{L^{n/s}(\Omega)},
\]
where $C_2=2^{1+1/\gamma}C_1$ depends only on $n,s$. This is
\begin{equation}\label{abp:before-abs}
 M\leq\frac{C_2}{\Lambda(d)}
       |\Omega|^{s/n}\|H\|_{L^{n/s}(\Omega)} .
\end{equation}

\smallskip

\noindent\textit{Step 4. Absorption of the negative tail mass.}
By the fact that  $H=g+k_-M$ and the triangle inequality in $L^{n/s}$, it follows by (\ref{abp:before-abs}) that
 \begin{align}\label{abp-2.2}
 M&\leq\frac{C_2}{\Lambda(d)}|\Omega|^{s/n}
          \|g\|_{L^{n/s}(\Omega)}
      +\frac{C_2k_-}{\Lambda(d)}|\Omega|^{2s/n}M .
 \end{align}
Let $\omega_n=|B_1|$, then $|\Omega|\leq\omega_n d^n$, since $\Omega\subset B_d(x_0)$ for some   $x_0$.
The coefficient of $M$ on the right is bounded by
\[
 \frac{C_2 k_-\omega_n^{2s/n}d^{2s}}{\Lambda(d)}
 \longrightarrow0\quad{\rm as}\ \, d\to 0^+.
\]
Choose $d_0\in(0,R_*/(2e))$, depending only on $n,s$ such that
$$ \frac{C_2 k_-\omega_n^{2s/n}d^{2s}}{\Lambda(d)}\leq \frac12\quad {\rm for}\ d\in(0,d_0].$$
which by (\ref{abp-2.2}),  leads to
\[
 M\leq\frac{2C_2}{\Lambda(d)} |\Omega|^{s/n}
             \|g\|_{L^{n/s}(\Omega)},
\]
which is (\ref{abp-0}).

Moreover, \eqref{abp}  follows by (\ref{abp-0}) and by the facts that $|\Omega|\leq\omega_n d^n$,
\[
 \|g\|_{L^{n/s}(\Omega)}
 \leq \|g\|_{L^\infty(\Omega)}^{1-s}
       \|g\|_{L^n(\Omega)}^s.
\]
We complete the proof.
\end{proof}

\medskip

At the end of this section, we give an application to  maximum principle for small domain,
which is the essential tool for the method of  moving planes.

\begin{corollary}\label{cor:abp}
Suppose  $\Omega\subset\R^n$ is a
nonempty bounded open set of diameter $d$
with $d=\operatorname{diam}(\Omega)<d_0$. Let
\(
 w\in L^\infty(\R^n)\cap C(\R^n)
       \cap C_{\rm loc}^{2s+}(\Omega)
\)
  verify that
 \[
 (-\Delta)^{s+\ln}w+c(x)w\geq0\quad\text{a.e. in }\Omega,\qquad
 c\in L^\infty(\Omega).
\]

Let $D_-=\{x\in\Omega:w(x)<0\}$.
There is a constant $C=C(n,s)$ such that if
\begin{equation}\label{abp:smallset}
 \frac{C}{\Lambda(d)}\|c^-\|_{L^\infty(\Omega)}
           |D_-|^{2s/n}<1,
\end{equation}
then $w\geq0$ in $\R^n$.
 \end{corollary}
\begin{proof}
If $D_-$ is nonempty it is open, and $w\geq0$ off $D_-$.
Its diameter $d_-\leq d$ and therefore $\Lambda(d_-)\geq\Lambda(d)$.
 For $d>0$ small,  $T_w=0$ relative to $D_-$ is still zero, since the additional region $\Omega\setminus D_-$ contributes
nothing, because all distances inside $\Omega$ are less than $R_*$.

In $D_-$,
$$-(-\Delta)^{s+\ln} w\leq cw\leq (cw)^+\leq\|c^-\|_\infty M, $$
where $M=\|w^-\|_\infty>0$.
It follows by (\ref{abp-0}) on $D_-$,
with $h=cw$ that
\[
 M\leq\frac{C}{\Lambda(d)}
       |D_-|^{2s/n}\|c^-\|_\infty M,
\]
which contradicts  \eqref{abp:smallset}. Hence $D_-=\emptyset$.
\end{proof}

\begin{remark}
The term $T_w$ in Corollary~\ref{cor:abp} is essential. Choose nonzero
$\varphi,\psi\in C_c^\infty(\R^n)$ with $\varphi,\psi\ge0$,
${\rm supp}\, \varphi\subset\Omega$ and $\dist({\rm supp}\psi,\Omega)>R_*$.
Then
\[
 \min_{\overline\Omega}(-\Delta)^{s+\ln}\psi
 =\min_{x\in\overline\Omega}\int_{\R^n}\psi(y)K_{s+\ln}^-(x-y)\,dy>0 .
\]
For $\bar t >\|(-\Delta)^{s+\ln} \varphi\|_\infty/\min_{\overline\Omega}(-\Delta)^{s+\ln}\psi$, the function $w=\bar t \psi-\varphi$ satisfies $(-\Delta)^{s+\ln} w\ge0$ in $\Omega$
and $w\ge0$ on $\Omega^c$, yet $w<0$ wherever $\varphi>0$.
 \end{remark}

\setcounter{equation}{0}
\section{Radial symmetry by moving planes}
\label{sec:symmetry}

 For the use of antisymmetric maximum principles in nonlocal symmetry
problems, see Jarohs and Weth \cite{JW16}.   Here $K_{s+\ln}$ is a signed function and non-monotone function, while the method of the moving planes needs decreasing monotonicity for the related  kernel.    To this end, we need do some suitable modification for the kernel.

Note that
\[
 K_{s+\ln}'(\rho)=-c_{n,s}\rho^{-{(n+2s)}-1}
          [2+ {(n+2s)}(b_{n,s}-2\ln\rho)].
\]
Thus $K_{s+\ln}$ is strictly decreasing on $(0, {R_{\rm m}})$, where
\[
 {R_{\rm m}}=\exp\big(\frac{b_{n,s}}2+\frac1{n+2s}\big).
\]
Fix $r\in(0, \frac12R_m]$ and define
\begin{equation}\label{sym:kernel}
 J_r(\rho)=
 \begin{cases}
 K_{s+\ln}(\rho)-K_{s+\ln}(2r),& \rho\in (0,2r),\\
 0,&\rho\ge2r.
 \end{cases}
\end{equation}
It is nonnegative and nonincreasing on $(0,\infty)$,
and strictly positive and strictly decreasing on $(0,2r)$.
This holds also if $2r= {R_{\rm m}}$, since $K_{s+\ln}'(\rho)<0$ for every
$\rho<R_m$. Furthermore,
\begin{equation}\label{sym:sing}
 J_r(\rho)\sim2c_{n,s}\rho^{-n-2s}\ln(1/\rho)
 \quad{\rm as}\ \, \rho\to0^+.
\end{equation}
Set the remainder kernel
$$M_r=K_{s+\ln} -J_r \in   L^1(\R^n),$$
then   $M_r(x)=K_{s+\ln}(2r)$ for $x\in B_{2r}$.
Let
$$\kappa_r=\int_{\R^n}M_r(|z|)\,dz$$ and
\[
 \mathcal L_r v(x)={\rm p.v.}\int_{\R^n}
             (v(x)-v(y))J_r(|x-y|)\,dy .
\]
For every bounded continuous $v=0$ off $B_r$ with the
local principal-value regularity,
\begin{equation}\label{sym:reduce}
 (-\Delta)^{s+\ln}v(x)=\mathcal L_r v(x)+\kappa_r v(x)
        -K_{s+\ln}(2r)\int_{B_r}v(y)\,dy,\quad x\in B_r,
\end{equation}
where we used the facts that   $M_r(x-y)=K_{s+\ln}(2r)$  for $x,y\in B_r$, $|x-y|<2r$ and
 $v=0$ in $B_r^c$.

As a consequence,  equation \eqref{eq 1} becomes
\begin{equation}\label{sym:equiv}
\left\{ \arraycolsep=1pt
\begin{array}{lll}
\mathcal L_r u=g_0(u)+K_{s+\ln}(2r)\int_{B_r}udz\ \ \ \ &
{\rm in} \ \, B_r,\\[2mm]
\quad u=0\quad & {\rm in}\ \,  B_r^c,
\end{array}
\right.
\end{equation}
where
$$g_0(t)=f(t)-\kappa_r t   $$
and
$K_{s+\ln}(2r)\int_{B_r}udz$ is a constant, which cancels in the reflected
difference equation.

For a unit vector $e\in\R^n$, define
\[
 T_\lambda=\{x:x\cdot e=\lambda\},\quad
 H_\lambda=\{x:x\cdot e<\lambda\},\quad
 x^\lambda=x+2(\lambda-x\cdot e)e .
\]
  For $x,y\in {H_\lambda}$,
\[
 |x-y^\lambda|^2-|x-y|^2
 =4(\lambda-x\cdot e)(\lambda-y\cdot e)>0 .
\]
Consequently, for $x,y\in  H_\lambda$,  $$|x-y|<|x-y^\lambda|$$
and
  \begin{equation}\label{sym:diff}
 J_r(|x-y|)-J_r(|x-y^\lambda|)\left\{ \arraycolsep=1pt
\begin{array}{lll}
>0\ \ \ \ & {\rm for}\  0<|x-y|< 2r,\\[2mm]
 =0\quad & {\rm for}\  |x-y|\geq 2r,
\end{array}
\right.
\end{equation}
 by the strictly monotonicity of $J_r$.

 A function $w$ is said to be antisymmetric with respect to $T_\lambda$ if
$ {w}(x^\lambda)=- {w}(x)$ for $x\in H_\lambda$

\begin{lemma}\label{lem:symtruncate}
Let $v\in C(\R^n)\cap L^\infty(\R^n)\cap C^{2s+}(D_-)$ be antisymmetric with respect to $T_\lambda$,
where $$D_-=\{x\in H_\lambda:v(x)<0\}. $$

  Set $\tilde v=- v^-$ on ${H_\lambda}$ and $\tilde v=0$
on $H_\lambda^c$,  then  $\tilde v=0$ on $D_-^c$ and
\begin{equation}\label{sym:trunc}
 \mathcal L_r \tilde v(x)\ge\mathcal L_r v(x)\quad(x\in D_-).
\end{equation}
\end{lemma}

\begin{proof}
At $x\in D_-\subset {H_\lambda}$, $\tilde v=v$ near $x$,
 then  we obtain
\[
 \begin{split}
 \mathcal L_r \tilde v(x)-\mathcal L_r v(x)
 &=\int_{\R^n}(v(y)-\tilde v(y))J_r(|x-y|)\,dy\\
 &=\int_{H_\lambda }v^+(y)[J_r(|x-y|)-J_r(|x-y^\lambda|)]\,dy +\int_{H_\lambda} v^-(y)J_r(|x-y^\lambda|)\,dy
 \\&\ge0,
 \end{split}
\]
 where we used \eqref{sym:diff}.
 \end{proof}

\begin{lemma} \label{lem:symweak}
Let $D\subset H_\lambda$ be bounded and open,  $v\in C(\R^n)\cap C^{2s+\varepsilon}(D) \cap L^\infty(\R^n)$ be
 antisymmetric with respect to $T_\lambda$.

Suppose pointwise that
\begin{equation}\label{sym:mp}
 \mathcal L_r v+c(x)v\ge0\text{ in }D,\qquad
 v\ge0\text{ on }H_\lambda\setminus D,
\end{equation}
where $c(x)\ge-C_0$ in $D$ for some finite $C_0\ge0$.

If there exists  $\eta_0=\eta_0(r,C_0)>0$  independent of the direction
and position of the plane and the shape of $D$ such that
$|D_-|<\eta_0 $,
then
 $$v\ge0\quad{\rm on}\ \, H_\lambda.$$

\end{lemma}
\begin{proof}
If $D_-$ is nonempty, it is bounded, open and contained in
$D$. The continuous function $v$ attains its negative minimum
$$a=v(x_0)<0\quad \text{ at some $x_0\in D_-$}$$
 on the plane it is zero
by antisymmetry, and off $D$ in $H_\lambda$, $v$ is nonnegative.

The truncation $\tilde v$ from Lemma~\ref{lem:symtruncate} has the
same global minimum $a$ at $x_0$, and vanishes on $D_-^c$.
Therefore
\[
 \mathcal L_r v(x_0)\le\mathcal L_r \tilde v(x_0)
 \le a\int_{\R^n\setminus D_-}J_r(|x_0-y|)\,dy .
\]
For the last inequality, all integrands at the minimum
are nonpositive and equal $a J_r(|x_0-y|)$ on $D_-^c$.
It can first be taken excluding a small ball and then
passed to the principal value, which exists since $ {\tilde v}=v$
near $x_0$. Since $x_0$ is interior to $D_-$, the complement
integral is finite. Using \eqref{sym:mp} and dividing by
$a<0$ gives
\begin{equation}\label{sym:upper}
 \int_{\R^n\setminus D_-}J_r(|x_0-y|)\,dy
 \le -c(x_0)\le C_0.
\end{equation}
Let $\omega_n=|B_1|$ and $\rho=(2|D_-|/\omega_n)^{1/n}$.
Then $|B_\rho(x_0)\setminus D_-|\ge|D_-|$.
For $0<\rho<2r$, monotonicity proves
\begin{equation}\label{sym:lower}
 \int_{\R^n\setminus D_-}J_r(|x_0-y|)\,dy
 \ge |D_-|J_r(\rho)=\tfrac12\omega_n\rho^n J_r(\rho).
\end{equation}
By \eqref{sym:sing}, the last quantity diverges as
$\rho\downarrow0$, with order $\rho^{-2s}\ln(1/\rho)$.

Choose $0<\rho_0<2r$ such that
$\tfrac12\omega_n\rho^nJ_r(\rho)>C_0$ for all
$0<\rho<\rho_0$, and set
$$\eta_0(r, C_0)=\frac12\omega_n\rho_0^n.$$
A contradiction arises from \eqref{sym:upper} and \eqref{sym:lower}
 if $|D_-|<\eta_0$.
Hence $D_-=\emptyset$.
\end{proof}

 Next we state the strong antisymmetric maximum principle.

\begin{lemma}
\label{lem:symstrong}
 Assume that  $D\subset H_\lambda$ be open and $v\in  C(\R^n)\cap C_{\rm loc}^{2s+\varepsilon}(D) \cap  L^\infty(\R^n)$ is antisymmetric
 with respect to $T_\lambda$, $v\ge0$ on $H_\lambda$ and
$$\mathcal L_r v+c(x)v\ge0\quad \text{pointwise in $D$,}$$
where  $c(x)\leq C_0$ for some $C_0>0$.

If $v(x_0)=0$ at $x_0\in D$, then
$v=0$ on $H_\lambda\cap B_{2r}(x_0)$.

Consequently,  if $D$ is
connected and $v\not\equiv0$ in $D$, then $v>0$ in $D$.
\end{lemma}
\begin{proof}
Reflect the integral on $H_\lambda^c$ into $H_\lambda$ to obtain
\[
 \mathcal L_r v(x_0)=
 -\int_{H_\lambda} v(y)[J_r(|x_0-y|)-J_r(|x_0-y^\lambda|)]\,dy\le0 .
\]
Indeed, choose $\beta=2s+\varepsilon<2$, $\beta\ne1$, with
$v\in C^\beta_{\rm loc}(D)$. If $\beta>1$, then $\nabla v(x_0)=0$.
In either case $|v(y)|\le C|y-x_0|^\beta$ near $x_0$, which ensures
absolute convergence. The reflected kernel is bounded near $x_0$.
The differential inequality at $x_0$ gives
$\mathcal L_r v(x_0)\ge0$, so the integral is zero.
The kernel difference is strictly positive for
$ y\in H_\lambda$, $0<|x_0-y|<2r$. Nonnegativity and continuity
therefore force $v=0$ on  $H_\lambda\cap B_{2r}(x_0)$.
The zero set in $D$ is relatively open and closed.
Connectedness proves the final claim.
\end{proof}

Now we are in a position to prove Theorem \ref{th 2} via the method of the moving planes.

 \begin{proof}[Proof of Theorem \ref{th 2}]
Let   $u\in C_0(B_r)\cap C^{2s+}(B_r)$ be a solution of (\ref{eq 1}) with
$r\in(0,\textcolor{red}{R_0}]$ and set  $M=\|u\|_\infty$. Without loss of generality,
we set the unit vector $e\in\R^n$ and move the plane from $\lambda=-r$
towards $\lambda=0$.  For $-r<\lambda<0$, set
\[
 \Sigma_\lambda=B_r\cap H_\lambda,\qquad
 u_\lambda(x)=u(x^\lambda),\qquad
 w_\lambda(x)=u_\lambda(x)-u(x).
\]
For $x\in\Sigma_\lambda$,
\begin{equation}\label{sym:in}
 |x^\lambda|^2-|x|^2=4\lambda(\lambda-x\cdot e)<0 .
\end{equation}
Hence $x^\lambda\in B_r$ as  we showed above,
$u$ verifies the equation \eqref{sym:equiv} and $w_\lambda$ does
\begin{equation}\label{sym:w}
 \mathcal L_r w_\lambda=a_\lambda(x)w_\lambda
 \qquad\text{in }\Sigma_\lambda,
\end{equation}
where
\[
 a_\lambda(x)=
 \begin{cases}
 \dfrac{g_0(u_\lambda(x))-g_0(u(x))}
       {u_\lambda(x)-u(x)},&w_\lambda(x)\ne0,\\
 0,&w_\lambda(x)=0,
 \end{cases}
\]
where we recall $g_0(t)=f(t)-\kappa_r t $.

At zeros both sides of the nonlinear difference vanish.
Since $f$ is locally Lipschitz and $0\le u,u_\lambda\le M$,
we have the uniform bound
\begin{equation}\label{sym:bound}
 |a_\lambda(x)|\le C_u:=
          \operatorname{Lip}_{[0,M]}(f)+|\kappa_r|.
\end{equation}
The Lipschitz constant on the compact interval is finite
by local Lipschitz continuity, and $C_u$ is independent of
$\lambda$. Also $w_\lambda$ is bounded, continuous,
locally $C^{2s+\varepsilon}$ on $\Sigma_\lambda$, and
antisymmetric with respect to $T_\lambda$. For
$x\in H_\lambda\setminus\Sigma_\lambda$, $u(x)=0$, so
\begin{equation}\label{sym:ext}
 w_\lambda(x)=u(x^\lambda)\ge0 .
\end{equation}

\medskip
\noindent\textit{Step 1. we  start to move  the plane.}
Let $\eta=\eta_0(r,C_u)>0$ from Lemma~\ref{lem:symweak}.
Since $|\Sigma_\lambda|\to0$ as $\lambda\to (-r)^+$,
there exists $\lambda_1\in(-r,0)$ for which
$|\Sigma_\lambda|<\eta$ for all $-r<\lambda\le\lambda_1$.
Apply the lemma with $v=w_\lambda$, $D=\Sigma_\lambda$ and
$c=-a_\lambda$. Equations \eqref{sym:w}--\eqref{sym:ext}
give
\begin{equation}\label{sym:start}
 w_\lambda\ge0\quad\text{on }H_\lambda,\qquad
 -r<\lambda\le\lambda_1.
\end{equation}
No restriction on the magnitude of $C_u$ is needed.

Next we show $w_\lambda$ is strict positivity for $ -r<\lambda\le\lambda_1$.
If  $w_\lambda\ge0$ on
$H_\lambda$ for any $\lambda\in(-r,0)$, we claim
\begin{equation}\label{sym:strict}
 w_\lambda>0\text{ in }\Sigma_\lambda.
\end{equation}
The cap $\Sigma_\lambda$ is connected. At the boundary point $x_b=-re$,
one has $x_b\in H_\lambda$ and
$x_b^\lambda=(2\lambda+r)e\in B_r$. Since $u$ is
continuous and zero on $B_r^c$, and positive in $B_r$,
\[
 w_\lambda(x_b)=u((2\lambda+r)e)-u(-re)>0.
\]
Thus, $w_\lambda\gneqq 0$ and it follows by Lemma~\ref{lem:symstrong} that
$w_\lambda>0\text{ in }\Sigma_\lambda.$

\medskip
\noindent\textit{Step 2. we push the moving planes to the limiting position.}
Let
\[
 \begin{split}
 \mathcal S=\{\,\lambda\in(-r,0):&
  \ w_\mu\ge0\text{ on }H_\mu \text{ for every }\mu\in(-r,\lambda]\,\},\qquad
 \bar\lambda=\sup\mathcal S .
 \end{split}
\]
This definition explicitly imposes the inequality at all
preceding planes, not merely at an isolated position.
By \eqref{sym:start}, $\mathcal S$ is nonempty and
$-r<\bar\lambda\le0$.
For every $-r<\mu<\bar\lambda$ the inequality holds
by the definition of supremum.
For fixed $x\in H_{\bar\lambda}$, choose
$\mu_j\in\mathcal S$ tending to $\bar\lambda$.
Eventually $x\in H_{\mu_j}$, and continuity of $u$ gives
\begin{equation}\label{sym:limit}
 w_{\bar\lambda}(x)\ge0\quad{\rm for}\ \, x\in H_{\bar\lambda}.
\end{equation}
If $\bar\lambda=0$, $w_0$ is defined using the central
plane and the same conclusion holds.

Suppose for contradiction that $\bar\lambda<0$.
By (\ref{sym:limit}) and (\ref{sym:strict}), $w_{\bar\lambda}>0$ in
$\Sigma_{\bar\lambda}$. By inner regularity of Lebesgue
measure, choose a nonempty compact set
$Q\subset\Sigma_{\bar\lambda}$ such that
\[
 |\Sigma_{\bar\lambda}\setminus Q|<\eta/3.
\]
There exists $\sigma>0$ with $w_{\bar\lambda}\ge2\sigma$
on $Q$ by continuity and compactness.
For all $\lambda>\bar\lambda$ sufficiently close to
$\bar\lambda$, $Q\subset\Sigma_\lambda$ by nesting,
and $\sup_Q|w_\lambda-w_{\bar\lambda}|<\sigma$.
Indeed, the reflected points change by
$2(\lambda-\bar\lambda)e$ and $u$ is uniformly continuous
on $\R^n$ because it is continuous and compactly supported.
Therefore $w_\lambda\ge\sigma$ on $Q$.

The cap volume is continuous in the plane position:
the characteristic functions converge a.e. as
$\lambda\to\bar\lambda$ and are bounded by $\mathbf{1}_{B_r}$.
Dominated convergence shows that there is $\delta>0$ with
$\bar\lambda+\delta<0$ such that, simultaneously for
every $\lambda\in(\bar\lambda,\bar\lambda+\delta]$,
\[
 |\Sigma_\lambda\setminus Q|<2\eta/3,\qquad
 w_\lambda\ge\sigma\quad\text{on }Q.
\]
By \eqref{sym:ext}, the negative set
$D_\lambda=\{x\in H_\lambda:w_\lambda(x)<0\}$
lies in $\Sigma_\lambda\setminus Q$, so
$|D_\lambda|<\eta$. The uniform bound \eqref{sym:bound}
allows Lemma~\ref{lem:symweak} to be applied for every one
of these planes. Hence $w_\lambda\ge0$ on $H_\lambda$
for every $\lambda\in(\bar\lambda,\bar\lambda+\delta]$.
This implies $\bar\lambda+\delta\in\mathcal S$,
a contradiction. Thus $\bar\lambda=0$.

\medskip
\noindent\textit{Step 3. Radial symmetry.}
With $\bar\lambda=0$, \eqref{sym:limit} states that
$u(x^0)\ge u(x)$ for $x\cdot e<0$.
Repeat the proof with $-e$ instead of $e$; the central
reflection is the same, and the opposite inequality follows
by reflecting the inequality in the other half-space.
Consequently $u(x^0)=u(x)$ everywhere.
Since $e$ is arbitrary, $u$ is invariant under every central
hyperplane reflection. For distinct $x,y$ of equal length,
the central reflection perpendicular to $x-y$ maps $x$ to $y$.
Thus $u(x)=U(|x|)$.

 Moreover, let $0\le t_1<t_2<r$. Choose $x=-t_2e$ and
$\lambda=-(t_1+t_2)/2\in(-r,0)$. We have
$x\in\Sigma_\lambda$ and $x^\lambda=-t_1e$.
Steps 1--2  give $w_\lambda(x)>0$, and so
\[
 U(t_1)=u(-t_1e)>u(-t_2e)=U(t_2).
\]
This proves strict radial decrease in the ordering sense.
It does not assert strict negativity of the derivative at
every radius.
\end{proof}

\setcounter{equation}{0}
\section{Existence and regularity}\label{sec:existence}

Throughout this section $n>2s$ and $q=2_s^*=2n/(n-2s)$.
For $4r<R_*$ and $v\in H^{s+\ln}_0(B_r)$, disjointness of
$B_r$ and $B_r-z$ when $|z|>2r$ gives
\[
 \int_{\R^n}|v(x+z)-v(x)|^2\,dx=2\|v\|_2^2\quad{\rm for}\ \, |z|>2r.
\]
Restricting the positive energy to $2r<|z|<4r$ therefore gives
\begin{equation}\label{exist:Poincare}
 \mathcal{E}_{s+\ln}^+(v,v)\geq A_{s+\ln}(r)\|v\|_2^2,
 \end{equation}
 where
$$
 A_{s+\ln}(r):=\int_{2r<|z|<4r}K_{s+\ln}^+(z)\,dz.
$$
More explicitly,
\[
 A_{s+\ln}(r)\geq \frac{c_{n,s}|\mathbb S^{n-1}|}{2s}
 (2^{-2s}-4^{-2s})r^{-2s}
 \bigl(b_{n,s}-2\ln(4r)\bigr).
\]
Consequently $A_{s+\ln}(r)\to+\infty$ as $r\to0^+$.
Choose $r_1>0$ depending only on $n,s,C_f$, with $r_1<\min(1,R_*/4)$,
such that $A_{s+\ln}(r)>2k_-+2C_f+2$ for all $0<r<r_1$. By
\eqref{exist:split}--\eqref{exist:Poincare},
\begin{equation}\label{exist:coercive}
 \mathcal E_{s+\ln}(v,v)\geq\tfrac12 \mathcal{E}_{s+\ln}^+(v,v),\qquad
 \mathcal E_{s+\ln}(v,v)\geq(A_{s+\ln}(r)-k_-)\|v\|_2^2 .
\end{equation}
Hence $\|v\|_{s+\ln}:=\mathcal E_{s+\ln}(v,v)^{1/2}$ is an equivalent Hilbert norm
on $H^{s+\ln}_0(B_r)$ for $0<r<r_1$. In particular
\[
 \lambda_{s+\ln,1}(B_r):=\inf_{0\ne v\in H^{s+\ln}_0(B_r)}
 \frac{\mathcal E_{s+\ln}(v,v)}{\|v\|_2^2}
 \geq A_{s+\ln}(r)-k_-\to+\infty\quad {\rm as}\ \, r\to0^+.
\]
The compact $L^2$ embedding proved below gives attainment of the infimum
by taking a minimizing sequence normalized in $L^2$.

We recall the critical compact embedding from \cite{ChenChenHauer2026}
and give a direct argument on balls. For related results on logarithmic
Bessel spaces see \cite{Chen2026potential}. Put
\[
 P_{s+\ln}^{\pm}(\xi)=\int_{\R^n}(1-\cos(z\cdot\xi))K^\pm(z)\,dz .
\]
Plancherel's identity for translations and Tonelli's theorem give
\[
 \cE_{s+\ln}^\pm(v,v)
 =\int_{\R^n}P_{s+\ln}^\pm(\xi)|\widehat v(\xi)|^2\,d\xi,\qquad
 0\le P_{s+\ln}^-(\xi)\le 2k_-.
\]
Differentiating the fractional Laplacian symbol at $s$ gives
\[
 P_{s+\ln}^+(\xi)-P_{s+\ln}^-(\xi)
 =\left.\partial_t|\xi|^{2t}\right|_{t=s}
 =|\xi|^{2s}\ln|\xi|^2=:m_s(\xi).
\]
We take $m_s(0)=0$. Differentiation under the integral follows from
$1-\cos(z\cdot\xi)\le C_\xi\min(1,|z|^2)$, uniformly for $t$ in
a compact subinterval of $(0,1)$ containing $s$. Thus
\[
 \cE_{s+\ln}(v,v)=\int_{\R^n}m_s(\xi)|\widehat v(\xi)|^2\,d\xi,
 \quad 1+P^+_{s+\ln}(\xi)\asymp 1+|\xi|^{2s}\ln(2+|\xi|^2).
\]

Since $\min_{\tau>0}\big((\tau^{2s} \ln\tau^2)\big)=-1/(es)$, for any $M>1$,
\begin{equation}\label{exist:fourierbound}
 \begin{split}
 \int_{\R^n}|\xi|^{2s}|\widehat v|^2\,d\xi
 &\leq M^{2s}\|v\|_2^2
  +\frac{\mathcal E_{s+\ln}(v,v)+(es)^{-1}\|v\|_2^2}
 {\ln M^2}.
 \end{split}
\end{equation}
Thus $H^{s+\ln}_0(B_r)$ embeds continuously in $H^s(\R^n)$.
The fractional Sobolev inequality implies
\begin{equation}\label{exist:sob}
 \|v\|_{L^{\frac{2n}{n-2s}}(B_r)}^2\leq C_r\|v\|_{s+\ln}^2
 \leq C_r \mathcal{E}_{s+\ln}^+(v,v).
\end{equation}
If $v_j\rightharpoonup v$ in $H^{s+\ln}_0(B_r)$ as $j\to+\infty$, Rellich compactness on a bounded
ball and the zero exterior condition give $v_j\to v$ in $L^2(\R^n)$ as $j\to+\infty$.
Applying \eqref{exist:fourierbound} to $v_j-v$, we first let
$j\to\infty$ and then $M\to\infty$.  Indeed, boundedness of the energies gives
\[
 \limsup_{j\to\infty}\int_{\R^n}|\xi|^{2s}
 |\widehat v_j-\widehat v|^2\,d\xi\le\frac{C}{\ln M^2}.
\]
Thus $v_j\to v$ strongly in $H^s(\R^n)$. By the fractional Sobolev inequality,
\begin{equation}\label{exist:compact}
 H^{s+\ln}_0(B_r)\hookrightarrow L^a(B_r)
 \quad\text{compactly for every }1\le a\le q .
\end{equation}

In particular, the embedding is compact at the fractional
critical exponent $q=\frac{2n}{n-2s}$, not merely at subcritical exponents.
This logarithmic gain is essential when $p=q-1$; see also
\cite{ChenChenHauer2026,Chen2026potential}.

For later use, $C_c^\infty(B_r)$ is dense in $H^{s+\ln}_0(B_r)$, and nonnegative
elements may be approximated by nonnegative test functions.
Indeed, for $0<\theta<1$ set $v_\theta(x)=v(x/\theta)$.
It is supported in $\overline{B_{\theta r}}$.
Writing $W(\xi)=1+|\xi|^{2s}\ln(2+|\xi|^2)$, we have for $1/2\le\theta<1$
\[
 \int W(\xi)|\widehat v_\theta(\xi)|^2\,d\xi
 =\theta^n\int W(\zeta/\theta)|\widehat v(\zeta)|^2\,d\zeta
 \le C\int W(\zeta)|\widehat v(\zeta)|^2\,d\zeta .
\]
Convergence of $v_\theta$ to $v$ as $\theta\uparrow1$ holds first for
Schwartz functions and then by density in the weighted Fourier norm.
Convolving $v_\theta$ with a smooth nonnegative mollifier of
radius less than $(1-\theta)r$ yields the asserted approximation.
Convergence of mollification in the same norm follows by dominated
convergence in Fourier variables.

\begin{proposition}\label{pr 5.1}
Assume that $n>2s$,    $f$ satisfies  $(\cF_1)$ and either $(\cF_{21})$ or $(\cF_{22})$.
 Then there exists $r_0>0$ such that for every $r\in(0,r_0)$,
problem \eqref{eq 1} admits a nontrivial nonnegative energy
solution $u\in H^{s+\ln}_0(B_r)$.
\end{proposition}
\begin{proof}

 {\it Part 1: Existence.   } We first show the  functional $\cI_{s+\ln}$ satisfies the Mountain-pass geometrical structure.

We do the zero extension for $f$
\[
\widetilde f(t)=
\left\{ \arraycolsep=1pt
\begin{array}{lll}
 f(t)\ \ \ \ &
{\rm if} \ \, t\geq 0, \\[2mm]
 0\quad & {\rm if} \ \,  t<0,
\end{array}
\right.
\]
and  let
$\widetilde F(t)=\int_0^t\widetilde f(a)\,da$.

A weak solution means a function $u\in H^{s+\ln}_0(B_r)$ satisfying
\begin{equation}\label{exist:weak}
 \mathcal E_{s+\ln}(u,v)=\int_{B_r}\widetilde f(u)v\,dx
 \quad\text{for every }v\in H^{s+\ln}_0(B_r).
\end{equation}
The related  functional
\[
 \cI_{s+\ln}(v)=\frac12\mathcal E_{s+\ln}(v,v)-\int_{B_r}\widetilde F(v)\,dx.
\]
By the growth bound in \eqref{con-1} and \eqref{exist:sob},
$ {\cI_{s+\ln}}\in C^1(H^{s+\ln}_0(B_r),\R)$ with
\[
 \langle\cI_{s+\ln}'(v),w\rangle =\mathcal E_{s+\ln}(v,w)-\int_{B_r}\widetilde f(v)w\,dx .
\]
Indeed, $\widetilde f$ is continuous with growth at most
$C_f(|t|+|t|^p)$, and its Nemytskii map is continuous from
$L^{p+1}(B_r)$ to $L^{(p+1)/p}(B_r)$, by strong convergence,
uniform integrability and the finite measure of $B_r$.

Since $A_{s+\ln}(r)-k_->2C_f$, \eqref{exist:coercive} and
\eqref{exist:sob} give
\[
 \begin{split}
 \cI_{s+\ln}(v)&\geq\tfrac12\|v\|_{s+\ln}^2-\tfrac{C_f}{2}\|v\|_2^2
 -\tfrac{C_f}{p+1}\|v\|_{p+1}^{p+1}\\
 &\geq\tfrac14\|v\|_{s+\ln}^2-C\|v\|_{s+\ln}^{p+1}.
 \end{split}
\]
Here and below constants in the proof for a fixed domain may
depend on $r$. Since $p>1$, there exist $\rho,\eta>0$ such that
$ \cI_{s+\ln}(v)\geq\eta$ whenever $\|v\|_{s+\ln}=\rho$.

Both alternative assumptions imply
\begin{equation}\label{exist:lower}
 \lim_{t\to+\infty}\frac{\widetilde F(t)}{t^2}=+\infty.
\end{equation}
Under $(\cF_{21})$,  $\widetilde F(T)>0$ and
\[
 \frac{d}{dt}\Big(\frac{\widetilde F(t)}{t^\mu}\Big)
 =\frac{t\widetilde f(t)-\mu \widetilde F(t)}{t^{\mu+1}}\geq0\quad{\rm for}\ \, t\geq T.
\]
Hence $\widetilde F(t)\geq \widetilde F(T)(t/T)^\mu$ for $t\geq T$, proving
\eqref{exist:lower} since $\mu>2$.

Under $(\cF_{22})$, monotonicity gives
\[
 \frac{\widetilde F(t)}{t^2}\geq
 \frac1{t^2}\int_{t/2}^t a\,\frac{\widetilde f(t/2)}{t/2}\,da
 =\frac38\,\frac{\widetilde f(t/2)}{t/2}\to+\infty\quad {\rm as}\ \, t\to+\infty.
\]
Choose a nonnegative, nonzero $\varphi_0\in C_c^\infty(B_r)$.
There is a measurable set $D\subset B_r$ of positive measure
and $a_0>0$ such that $\varphi_0\geq a_0$ on $D$.
As $\widetilde F$ is nondecreasing by \eqref{con-1},
\[
 \frac{ \cI_{s+\ln}(t\varphi_0)}{t^2}\leq
 \tfrac12\|\varphi_0\|_{s+\ln}^2-
 |D|a_0^2\frac{\widetilde F(ta_0)}{(ta_0)^2}\to-\infty\quad {\rm as}\ \, t\to+\infty.
\]
We may choose $t_0>1$ with $\|t_0\phi_0 \|_{s+\ln}>\rho$ and $ \cI_{s+\ln}(t_0\phi_0)<0$.\medskip

 {\it Secondly, we show (PS) condition. }   We verify the Cerami condition: every sequence $(v_j)\subset H^{s+\ln}_0(B_r)$
with
\begin{equation}\label{exist:cerami}
 |\cI_{s+\ln}(v_j)|\leq C,\qquad
 (1+\|v_j\|_{s+\ln})\|\cI_{s+\ln}'(v_j)\|_{H^{s+\ln}_0(B_r)^*}\longrightarrow0\quad {as}\ j\to+\infty
\end{equation}
has a strongly convergent subsequence. In particular,
$\cI_{s+\ln}'(v_j)[v_j]=o(1)$.

\medskip
\noindent\textit{ In the case $(\cF_{21})$:}
The Ambrosetti--Rabinowitz inequality for $t\geq T$, continuity on
$[0,T]$, and the zero extension on $(-\infty,0)$ yield a constant
$C_T\geq0$ with
\[
 \frac1\mu\widetilde f(t)t-\widetilde F(t)\geq-C_T
 \qquad(t\in\R).
\]
Therefore
\begin{equation}\label{exist:PSbounded}
 \begin{split}
 \cI_{s+\ln}(v_j)-\frac1\mu \cI_{s+\ln}'(v_j)[v_j]
 &=\Big(\frac12-\frac1\mu\Big)\|v_j\|_{s+\ln}^2+\int_{B_r}\Big(
 \frac1\mu\widetilde f(v_j)v_j-\widetilde F(v_j)\Big)dx\\
 &\geq\Big(\frac12-\frac1\mu\Big)\|v_j\|_{s+\ln}^2
 -C_T|B_r|.
 \end{split}
\end{equation}
The left-hand side is bounded and $\mu>2$; hence $(v_j)$ is bounded.

\medskip
\noindent\textit{In the case $(\cF_{22})$:}
This case does not use the Ambrosetti--Rabinowitz condition.
Define the continuous function
\[
 \cG(t)=t\widetilde f(t)-2\widetilde F(t)\quad{\rm for}\  t\in\R.
\]
It is zero on $(-\infty,0]$, and nonnegative and nondecreasing on
$[0,\infty)$. Indeed, local Lipschitz continuity implies that $f$
is differentiable a.e., and monotonicity of $f(t)/t$ implies
$t f'(t)-f(t)\geq0$ a.e. on $(0,\infty)$. Consequently
$\cG'(t)=tf'(t)-f(t)\geq0$ there and $G(0)=0$.
In particular $\cG(\theta t)\leq \cG(t)$ for every $t\in\R$ and
$\theta\in[0,1]$. From \eqref{exist:cerami},
\begin{equation}\label{exist:Gbound}
 \int_{B_r}\cG(v_j)\,dx
 =2\cI_{s+\ln}(v_j)-\cI_{s+\ln}'(v_j)[v_j]\leq C.
\end{equation}

Assume for contradiction, along a subsequence, that
$N_j:=\|v_j\|_{s+\ln}\to\infty$, and put $w_j=v_j/N_j$.
Then $\|w_j\|_{s+\ln}=1$. By the compact embedding
\eqref{exist:compact}, after passage to a subsequence,
$w_j\rightharpoonup w$ in $H^{s+\ln}_0(B_r)$, $w_j\to w$ in $L^{p+1}(B_r)$,
and $w_j\to w$ a.e. in $B_r$.
The energy identity gives
\[
 \int_{B_r}\frac{\widetilde F(v_j)}{N_j^2}\,dx
 =\frac12-\frac{ \cI_{s+\ln}(v_j)}{N_j^2}\longrightarrow\frac12.
\]
If the set $\{w>0\}$ had positive measure, then for a.e. point
in that set $v_j=N_jw_j\to+\infty$ and
\[
 \frac{\widetilde F(v_j)}{N_j^2} \to+\infty\quad {\rm as}\ j\to+\infty
\]
by \eqref{exist:lower}. Fatou's lemma, using nonnegativity of
$\widetilde F$, contradicts the preceding bounded integral.
Thus $w\leq0$ a.e., and $w_j^+\to0$ in $L^{p+1}(B_r)$ and
in $L^2(B_r)$.

Now let $b_j=\max_{\theta\in[0,1]}\cI_{s+\ln}(\theta v_j)$.
For every fixed $R>0$, eventually $R/N_j\leq1$ and hence
\[
 \begin{split}
 b_j \geq  \cI_{s+\ln}((R/N_j)v_j) &=  \cI_{s+\ln}(R w_j) \\&=\tfrac12 R^2-\int_{B_r}\widetilde F(R w_j^+)\,dx
\to\tfrac12 R^2\quad {\rm as}\ j\to +\infty.
 \end{split}
\]
The integral converges to zero by \eqref{con-1} and the strong
convergence of $w_j^+$. As $R>0$ can be arbitrarily large,
$b_j\to+\infty$.
For large $j$, a maximizing $\theta_j$ is in $(0,1)$ because
$\cI_{s+\ln}(0)=0$ and $\cI_{s+\ln}(v_j)$ is bounded. Therefore
$\cI_{s+\ln}'(\theta_j v_j)[\theta_j v_j]=0$ and
\[
 2b_j=\int_{B_r}\cG(\theta_j v_j)\,dx
 \leq\int_{B_r}\cG(v_j)\,dx\leq C
\]
by \eqref{exist:Gbound}. This is a contradiction.
So $(v_j)$ is bounded  under $(\cF_{22})$.

\medskip

\noindent\textit{Strong convergence and the minimax level.}
In either case, passing to a subsequence we have
$v_j\rightharpoonup v$ in $H^{s+\ln}_0(B_r)$ and $v_j\to v$ in $L^{p+1}(B_r)$
by \eqref{exist:compact}, also when $p+1=q$. The Nemytskii
growth estimate shows that
\[
 \int_{B_r}\widetilde f(v_j)(v_j-v)\,dx\to0\quad {\rm as}\ j\to +\infty.
\]
More explicitly, the absolute value is bounded by
\[
 C_f\big(\|v_j\|_2\|v_j-v\|_2+
 \|v_j\|_{p+1}^p\|v_j-v\|_{p+1}\big)\to0\quad {\rm as}\ j\to +\infty.
\]
Together with $ {\cI_{s+\ln}}'(v_j)[v_j-v]\to0$, this yields
$\mathcal E_{s+\ln}(v_j,v_j-v)\to0$. Since
$\mathcal E_{s+\ln}(v,v_j-v)\to0$, we conclude $\|v_j-v\|_{s+\ln}\to0$.

The mountain-pass theorem with the Cerami condition
(see \cite{GasinskiPapageorgiou2006}) yields a critical point
$u\in H^{s+\ln}_0(B_r)$ of energy
\[
 \cI_{s+\ln}(u)=\inf_{\gamma\in\Gamma_r}\ \max_{0\leq t\leq1}  \cI_{s+\ln} (\gamma(t))
 \geq\eta>0.
\]
where \[
 \Gamma_r=\{\gamma\in C([0,1],H^{s+\ln}_0(B_r)):
                \gamma(0)=0,\ \gamma(1)= {t_0\varphi_0}\}.
\]

Thus $u\not\equiv0$ and \eqref{exist:weak} holds.\medskip

The mountain-pass theorem under the Cerami condition
\cite{GasinskiPapageorgiou2006} gives a critical point $u$ satisfying
\[
 \cI_{s+\ln}(u)=\inf_{\gamma\in\Gamma_r}
 \max_{0\le t\le1}\cI_{s+\ln}(\gamma(t))\ge\eta>0 .
\]

 {\it Finally, we show that  the weak solution is  nonnegative. } The truncation $u^-:=\max(-u,0)$ belongs to $H^{s+\ln}_0(B_r)$ because the map
$t\mapsto t^-$ is Lipschitz and vanishes at zero.

 Note that
$$(a-b)(a^--b^-)\leq-|a^--b^-|^2\quad \text{for all real $a,b$}, $$
then
\[
 \mathcal E_{s+\ln}(u,u^-)\leq-\mathcal{E}_{s+\ln}^+(u^-,u^-)+k_-\|u^-\|_2^2
 =-\|u^-\|_{s+\ln}^2.
\]
However $\widetilde f(u)u^-=0$ a.e., so testing
\eqref{exist:weak} with $u^-$ shows $u^-=0$. Therefore $u\geq0$ in $\R^n$. \smallskip
\end{proof}
\begin{proposition}\label{pr 5.2}
Assume that $n>2s$ and $0<r<r_0\le r_1$ and $f$ verifies $(\cF_1)$.  Let  $u\in H^{s+\ln}_0(B_r)$ satisfy \eqref{exist:weak}.
Then $u$ has a representative satisfying
\[
 u\in L^\infty(\R^n)\cap C(\R^n)\cap C^{2s+\varepsilon}_{\rm loc}(B_r)
 \qquad
 \left(0<\varepsilon<\min\{s,2-2s\},\quad 2s+\varepsilon\ne1\right).
\]
Moreover, for every $x\in B_r$,
\[
 {\rm p.v.}\!\int_{\R^n}(u(x)-u(y))K_{s+\ln}(x-y)\,dy=f(u(x)),
 \qquad 0\le u(x)\le C(r-|x|)^s .
\]
If $u\not\equiv0$, then $u>0$ in $B_r$.
\end{proposition}

\begin{proof}
Write $\|\cdot\|_a=\|\cdot\|_{L^a(B_r)}$. Recall that
\[
 \cE_{s+\ln}^+(v,w)=\frac12\iint_{\R^n\times\R^n}
 (v(x)-v(y))(w(x)-w(y))K_{s+\ln}^+(x-y)\,dx\,dy,\quad
 k_-=\int_{\R^n}K_{s+\ln}^-(z)\,dz .
\]

\noindent\textit{Step 1. Truncation and the critical exponent.}
Testing \eqref{exist:weak} with $u^-=\max\{-u,0\}$ gives, by
\eqref{exist:split} and \eqref{exist:coercive},
\[
 0=\int_{B_r}\widetilde f(u)u^-\,dx=\cE_{s+\ln}(u,u^-)
 \le -\cE_{s+\ln}^+(u^-,u^-)+k_-\|u^-\|_2^2
 \le -\tfrac12\cE_{s+\ln}^+(u^-,u^-).
\]
Thus $u\ge0$ a.e. by \eqref{exist:Poincare}, and
\begin{equation}\label{exist:positiveweak}
 \cE_{s+\ln}^+(u,v)=\int_{B_r}Gv\,dx,\qquad
 G=f(u)+k_-u,\qquad v\in H^{s+\ln}_0(B_r).
\end{equation}
Put
\[
 q=2_s^*=\frac{2n}{n-2s},\qquad m=\frac{n}{2s},\qquad
 \chi=m'=\frac{m}{m-1}=\frac q2>1,\qquad V=k_-+C_f(1+u^{p-1}).
\]
By \eqref{con-1} and \eqref{exist:sob},
\[
 0\le G\le Vu,\qquad (p-1)m\le(q-2)m=q,\qquad
 \int_{B_r}V^m\,dx\le C\bigl(|B_r|+\|u\|_q^q\bigr)<\infty .
\]
For $\ell>0$, $\beta\ge1$ and $a\ge0$, set
\[
 h(a)=a\min\{a,\ell\}^{\beta-1},\quad
 g(a)=a\min\{a,\ell\}^{2\beta-2},\quad
 w_\ell=h(u),\qquad v_\ell=g(u).
\]
Both maps are Lipschitz and vanish at zero. Hence $w_\ell,v_\ell\in
H^{s+\ln}_0(B_r)$ and $uv_\ell=w_\ell^2$. Since
\[
 \frac{h'(a)^2}{g'(a)}
 =\begin{cases}\beta^2/(2\beta-1),&0<a<\ell,\\1,&a>\ell,\end{cases}
 \qquad \frac{\beta^2}{2\beta-1}\le\beta ,
\]
for $0\le b<a$ we have
\[
 |h(a)-h(b)|^2
 \le (a-b)\int_b^a h'(\tau)^2\,d\tau
 \le\beta(a-b)(g(a)-g(b)).
\]
By symmetry the inequality holds for all $a,b\ge0$. Integrating against
$\tfrac12 {K_{s+\ln}^+}(x-y)\,dx\,dy$ and using \eqref{exist:sob} and \eqref{exist:positiveweak} gives
\begin{equation}\label{exist:mose}
 \begin{aligned}
 \|w_\ell\|_q^2
 &\le C_r\cE^+(w_\ell,w_\ell)
 \le C_r\beta\cE_{s+\ln}^+(u,v_\ell)\\
 &= C_r\beta\int_{B_r}Gv_\ell\,dx
 \le C_r\beta\int_{B_r}Vw_\ell^2\,dx .
 \end{aligned}
\end{equation}
Fix $\beta$ such that $u\in L^{2\beta}(B_r)$. Since $2m'=q$,
\[
 \int_{B_r}Vw_\ell^2\,dx
 \le H\|w_\ell\|_2^2+
 \left(\int_{\{V>H\}}V^m\,dx\right)^{1/m}\|w_\ell\|_q^2 .
\]
Choose $H=H_\beta$ independently of $\ell$ so that
$C_r\beta\|V\mathbf1_{\{V>H_\beta\}}\|_m\le1/2$. Then
\[
 \tfrac12\|w_\ell\|_q^2\le C_r\beta H_\beta\|w_\ell\|_2^2
 \le C_r\beta H_\beta\|u\|_{2\beta}^{2\beta}.
\]
As $w_\ell\uparrow u^\beta$ when $\ell\to\infty$,
\[
 \|u\|_{2\beta\chi}^{2\beta}\le
 2C_r\beta H_\beta\|u\|_{2\beta}^{2\beta}.
\]
Taking $\beta_j=\chi^j$ gives
\[
 u\in L^2(B_r)\ \Longrightarrow\
 u\in L^{2\chi^j}(B_r)\quad(j\ge0)
 \ \Longrightarrow\ u\in\bigcap_{1\le a<\infty} L^a(B_r).
\]

\medskip
\noindent\textit{Step 2. The $L^\infty$ estimate.}
Fix $m<t<\infty$. Then $V\in L^t(B_r)$ and
\[
 t'=\frac{t}{t-1},\qquad \theta=\frac mt\in(0,1),\qquad
 \frac1{2t'}=\frac{1-\theta}{2}+\frac{\theta}{q}.
\]
With $A=\max\{1,C_r\|V\|_t\}$, \eqref{exist:mose} yields
\[
 \|w_\ell\|_q^2\le A\beta\|w_\ell\|_{2t'}^2
 \le A\beta\|w_\ell\|_q^{2\theta}\|w_\ell\|_2^{2(1-\theta)} .
\]
Consequently
\[
 \|w_\ell\|_q\le(A\beta)^{1/[2(1-\theta)]}\|w_\ell\|_2
 \quad\Longrightarrow\quad
 \|u\|_{2\beta\chi}\le(A\beta)^{1/[2\beta(1-\theta)]}\|u\|_{2\beta}
 \quad(\ell\to\infty).
\]
For $N\ge1$ we infer
\begin{align*}
 \|u\|_{2\chi^N}
 &\le\|u\|_2\prod_{j=0}^{N-1}(A\chi^j)^{\chi^{-j}/[2(1-\theta)]}\\
 &\le\|u\|_2\exp\!\left[\frac{1}{2(1-\theta)}
 \left(\frac{\chi\ln A}{\chi-1}
       +\frac{\chi\ln\chi}{(\chi-1)^2}\right)\right].
\end{align*}
Letting $N\to\infty$ gives $u,G\in L^\infty(B_r)$.

\medskip
\noindent\textit{Step 3. Interior regularity.}
Let $B\Subset B_r$ be a ball and choose $\eta\in C_c^\infty(B_r)$
with $\eta=1$ near $\overline B$. By polarization of the Fourier
identity,
\[
 \widehat{ (-\Delta)^{s+\ln}u}(\xi)=m_s(\xi)\widehat u(\xi),\qquad
 m_s(\xi)=|\xi|^{2s}\ln|\xi|^2,\]
 \[
 \langle  (-\Delta)^{s+\ln} u,\varphi\rangle=\cE_{s+\ln}(u,\varphi)
 =\int_{B_r}f(u)\varphi\,dx\quad(\varphi\in C_c^\infty(B_r)).
\]
In $\cS'(\R^n)$ write
\[
 (-\Delta)^{s+\ln}u=F+T,\qquad F=\eta f(u),\qquad T=(1-\eta) {(-\Delta)^{s+\ln}u},\qquad
 d_0=\dist(\overline B,\supp(1-\eta))>0 .
\]
For $\varphi\in\cS(\R^n)$, symmetry of $K$ gives
\begin{align*}
 |\langle  (-\Delta)^{s+\ln}u,\varphi\rangle|
 &\le\|u\|_1\| (-\Delta)^{s+\ln}\varphi\|_\infty\\
 &\le C\|u\|_1\|\varphi\|_{C^2(\R^n)}
 \int_{\R^n}\min\{1,|z|^2\}|K_{s+\ln}(z)|\,dz
\\& \le C_{n,s}\|u\|_1\|\varphi\|_{C^2(\R^n)} .
\end{align*}

Choose $\rho\in C_c^\infty(\R^n)$ with $\rho=1$ on $B_1$ and
$\rho=0$ outside $B_2$. Put $\varphi_0(\xi)=\rho(\xi)-\rho(2\xi)$.
Then
\[
 1=\rho(\xi/2)+\sum_{j=2}^\infty\varphi_0(2^{-j}\xi),\qquad
 \supp\varphi_0\subset\{1/2\le|\xi|\le2\}.
\]
Write $\widehat{b(D)v}=b\widehat v$ and set $u_j=\varphi_0(2^{-j}D)u$ for $j\ge2$. Since
$|\xi|\ge2^{j-1}$ on the corresponding annulus,
\begin{align*}
 u_j=P_j*F+P_j*T,
 \end{align*}
 where
 \begin{align*}
 P_j(z)&=\frac1{(2\pi)^n}\int_{\R^n}e^{iz\cdot\xi}
 \frac{\varphi_0(2^{-j}\xi)}{|\xi|^{2s}\ln|\xi|^2}\,d\xi\\*
 &=\frac{2^{j(n-2s)}}{(2\pi)^n}\int_{\R^n}e^{i2^jz\cdot\omega}
 {\frac{\varphi_0(\omega)}
 {|\omega|^{2s}(2j\ln2+\ln|\omega|^2)}}\,d\omega.
\end{align*}
Letting $a_j(\omega)=\frac{\varphi_0(\omega)}{|\omega|^{2s}(2j\ln2+\ln|\omega|^2)}$,
extend each quotient by zero off its annulus. On $\supp\varphi_0$, $2j\ln2+\ln|\omega|^2\ge2(j-1)\ln2$, so
$\|\partial^\nu a_j\|_\infty\le C_\nu/j$. Applying
$(1-\Delta_\omega)^N$ to the exponential and integrating by parts gives
\begin{equation}\label{reg:kernel}
 |\partial^\gamma P_j(z)|
 \le\frac{C_{\gamma,N}}{j}\,
 2^{j(n+|\gamma|-2s)}(1+2^j|z|)^{-2N}.
\end{equation}
In particular, for $0\le a\le s$,
\[
 \int_{\R^n}\partial^\gamma P_j(z)\,dz=0,\qquad
 \int_{\R^n}|z|^a|\partial^\gamma P_j(z)|\,dz
 \le \frac{C_\gamma}{j}\,2^{j(|\gamma|-2s-a)} .
\]
For $x\in B$ and any $M>0$, \eqref{reg:kernel} yields
\begin{align*}
 |\partial^\gamma(P_j*T)(x)|
 &=\big|\langle  {(-\Delta)^{s+\ln}u},(1-\eta(\cdot))\partial^\gamma P_j(x-\cdot)\rangle\big|\\
 &\le C_\eta\|u\|_1\sum_{|\nu|\le2}
 \sup_{|z|\ge d_0}|\partial^{\gamma+\nu}P_j(z)|
 \le C_{\gamma,M,B,\eta}\|u\|_1\,2^{-jM}.
\end{align*}
Set $X_0=L^\infty(\R^n)$ and $X_s=C^s(\R^n)$. For $a=0,s$ and $F\in X_a$,
\[
 \|\partial^\gamma(P_j*F)\|_{L^\infty(\R^n)}
 \le 2\|F\|_{X_a}\int_{\R^n}|z|^a|\partial^\gamma P_j(z)|\,dz
 \le \frac{C_\gamma}{j}\,2^{j(|\gamma|-2s-a)}\|F\|_{X_a}.
\]
Here for $a=s$ we used $F(x-z)-F(x)$ in the convolution.
For $k=0,1$ and $0<\lambda<1$, the inequality
\[
 [D^k u_j]_{C^\lambda(B)}
 \le (2\|D^ku_j\|_{L^\infty(B)})^{1-\lambda}
       \|D^{k+1}u_j\|_{L^\infty(B)}^\lambda
\]
therefore gives, for $\tau=k+\lambda<2s+a$,
\[
 \sum_{j=2}^\infty\|u_j\|_{C^\tau(B)}
 \le C(\|F\|_{X_a}+\|u\|_1)
 \sum_{j=2}^\infty 2^{-j(2s+a-\tau)}<+\infty .
\]
Since $u=\rho(D/2)u+\sum_{j\ge2}u_j$ and $\rho(D/2)u$ is smooth,
the choices $(a,\tau)=(0,s)$ and $(s,2s+\varepsilon)$ give successively
\[
 f(u)\in L^\infty(B_r)
 \ \Longrightarrow\ u\in C^s_{\rm loc}(B_r)
 \ \Longrightarrow\ f(u)\in C^s_{\rm loc}(B_r)
 \ \Longrightarrow\ u\in C^{2s+\varepsilon}_{\rm loc}(B_r).
\]
Indeed, on every $B'\Subset B_r$,
$[f(u)]_{C^s(B')}\le {\rm Lip}_{[0,\|u\|_\infty]}(f)[u]_{C^s(B')}$,
and $2s+\varepsilon<\min\{3s,2\}$.

\medskip
\noindent\textit{Step 4. The principal value and strict positivity.}
Let $\delta_z^2u(x)=2u(x)-u(x+z)-u(x-z)$ and
$0<b<\min\{1,\dist(\overline B,\partial B_r)/2\}$.
For $x\in B$ and $|z|<b$,
\[
 |\delta_z^2u(x)|\le C_B|z|^{2s+\varepsilon},\qquad
 \int_0^b t^{\varepsilon-1}(1+|\ln t|)\,dt
 =b^\varepsilon\left(\frac{1-\ln b}{\varepsilon}
                         +\frac1{\varepsilon^2}\right).
\]
It follows that, uniformly on $B$,
\begin{align*}
(-\Delta)^{s+\ln}_\delta u(x)&:=\int_{|z|>\delta}(u(x)-u(x+z))K_{s+\ln}(z)\,dz\\[1mm]
 &\to
 \frac12\int_{\R^n}\delta_z^2u(x)K_{s+\ln}(z)\,dz\quad  ({\rm as}\ \delta\to0^+)
 \\[1mm]&=: \mathcal L u(x).
\end{align*}
Since $K_{s+\ln}\mathbf1_{\{|z|>\delta\}}\in L^1(\R^n)$, each $L_\delta u$
is continuous in $B$. In fact, putting $K_\delta=K_{s+\ln}\mathbf1_{\{|z|>\delta\}}$, we have
\[
 \big|(K_\delta*u)(x+h)-(K_\delta*u)(x)\big|
 \le \|u\|_\infty\|K_\delta(\cdot+h)-K_\delta\|_{L^1(\R^n)}
 \longrightarrow0\quad(h\to0).
\]
Thus $\mathcal L u\in C(B)$. For $\varphi\in C_c^\infty(B)$, Fubini's theorem
and Cauchy--Schwarz give
\begin{align*}
 \int_B\varphi\,\mathcal L u\,dx
 &=\lim_{\delta\downarrow0}\frac12\iint_{|x-y|>\delta}
 (u(x)-u(y))(\varphi(x)-\varphi(y))K_{s+\ln}(x-y)\,dx\,dy
\\[1mm]& =\cE_{s+\ln}(u,\varphi)=\int_B\varphi f(u)\,dx .
\end{align*}
Thus $\mathcal L u=f(u)$ everywhere in $B_r$. If $u\not\equiv0$
and $u(x_0)=0$ for some $x_0\in B_r$, then $2r<R_*$ implies
\[
 0=f(0)=\mathcal L u(x_0)
 =-\lim_{\delta\downarrow0}\int_{B_r\setminus B_\delta(x_0)}
 u(y)K_{s+\ln}(x_0-y)\,dy<0 ,
\]
a contradiction.

\medskip
\noindent\textit{Step 5. A half-space barrier of order $s$.}
Fix $e\in\mathbb S^{n-1}$ and $a\in\R$. Write
$h(x)=(a-e\cdot x)_+^s$ and $d=a-e\cdot x>0$.
Keep the exponent $s$ fixed and take $s/2<t_-<s<t_+<1$.
For $t\in[t_-,t_+]$ and $\tau\ne0$,
\[
 c_{n,t}\int_{\R^{n-1}}\frac{dy'}{(|y'|^2+\tau^2)^{(n+2t)/2}}
 =c_{n,t}\frac{\pi^{(n-1)/2}\Gamma(t+1/2)}{\Gamma(n/2+t)}
 |\tau|^{-1-2t}=c_{1,t}|\tau|^{-1-2t}.
\]
Integrating the second difference in the tangential variables
(with no integration if $n=1$) and setting $z=1+\tau/d$, we get
\begin{equation}\label{exist:half}
 \begin{aligned}
 (-\Delta)^t h(x)
 &=\frac{c_{1,t}}2\int_{\R}
 \frac{2d^s-(d+\tau)_+^s-(d-\tau)_+^s}{|\tau|^{1+2t}}\,d\tau
 =d^{s-2t}H(t),\\
 H(t)&=c_{1,t}\,{\rm p.v.}\!\int_{\R}
 \frac{1-z_+^s}{|1-z|^{1+2t}}\,dz .
 \end{aligned}
\end{equation}
For $0<\delta<1/2$, integration by parts on each side of $1$ yields
\begin{align*}
 2t\int_{|z-1|>\delta}\frac{1-z_+^s}{|1-z|^{1+2t}}\,dz
 &=\frac{2-(1-\delta)^s-(1+\delta)^s}{\delta^{2t}}\\
 &\quad+s\int_0^{1-\delta}\frac{z^{s-1}}{(1-z)^{2t}}\,dz
 -s\int_{1+\delta}^\infty\frac{z^{s-1}}{(z-1)^{2t}}\,dz .
\end{align*}
The first term is $O(\delta^{2-2t})$. In the last integral,
$z=1/y$ gives
\[
 \int_{1+\delta}^\infty\frac{z^{s-1}}{(z-1)^{2t}}\,dz
 =\int_0^{1/(1+\delta)}\frac{y^{2t-s-1}}{(1-y)^{2t}}\,dy
 =\int_0^{1-\delta}\frac{y^{2t-s-1}}{(1-y)^{2t}}\,dy
 +O(\delta^{2-2t}).
\]
Thus
\[
 H(t)=\frac{s c_{1,t}}{2t}\int_0^1
 \frac{z^{s-1}-z^{2t-s-1}}{(1-z)^{2t}}\,dz,\qquad H(s)=0 .
\]
For $Q_t(z)=(z^{s-1}-z^{2t-s-1})(1-z)^{-2t}$,
\[
 |Q_t(z)|+|\partial_tQ_t(z)|\le C
 \begin{cases}
 z^{2t_--s-1}(1+|\ln z|),&0<z\le1/2,\\
 (1-z)^{1-2t_+}(1+|\ln(1-z)|),&1/2<z<1 .
 \end{cases}
\]
Both bounds are integrable. For fixed $d>0$,
$|\delta_z^2h(x)|=O_d(|z|^2)$ at zero and $O_d(|z|^s)$ at infinity.
Since
\[
 \int_0^1\rho^{1-2t_+}(1+|\ln\rho|)\,d\rho+
 \int_1^\infty\rho^{s-1-2t_-}(1+\ln\rho)\,d\rho<\infty ,
\]
we may differentiate \eqref{exist:half} at $t=s$. Since
\[
 Q_s(z)=0,\qquad
 \left.\partial_t Q_t(z)\right|_{t=s}
 =-\frac{2z^{s-1}\ln z}{(1-z)^{2s}},
\]
we obtain
\begin{equation}\label{exist:halfL}
 \begin{aligned}
 (-\Delta)^{s+\ln}h(x)&=d^{-s}\bigl(H'(s)-2H(s)\ln d\bigr)=\kappa_s d^{-s},\\
 \kappa_s&=c_{1,s}\int_0^1
 \frac{-z^{s-1}\ln z}{(1-z)^{2s}}\,dz>0 .
 \end{aligned}
\end{equation}

\medskip
\noindent\textit{Step 6. Comparison up to the boundary.}
Let $L_J$ denote the principal-value operator with kernel $J$.
For $0<d<1$, \eqref{exist:halfL} gives
\[
  (-\Delta)^{s+\ln}_+h(x)= (-\Delta)^{s+\ln} h(x)+\int_{\R^n}(h(x)-h(x+z))K_{s+\ln} ^-(z)\,dz
 \ge\kappa_s d^{-s}-C_*,\]
where
\[ C_*=\int_{\R^n}(1+|z|)^s K_{s+\ln}^-(z)\,dz<\infty .
\]
Choose $b_*\in(0,1)$ with $\kappa_s b_*^{-s}\ge1+C_*$.
For $0<\lambda<b_*/2$, take $a=r+\lambda$ and set
$d_\lambda(x)=r+\lambda-e\cdot x$. Choose smooth cutoffs
$0\le\omega,\theta\le1$ with
\[
 \omega\in C_c^\infty(\R^n),\quad \omega=1\ \text{on }B_{r+1},
 \qquad
 \theta(t)=0\ \text{for }t\le1/2,\quad
 \theta(t)=1\ \text{for }t\ge1 .
\]
The function
\[
 \psi_\lambda(x)=\omega(x)\theta(d_\lambda(x)/\lambda)
                         (d_\lambda(x))_+^s\in C_c^\infty(\R^n)
\]
satisfies $0\le\psi_\lambda\le h$ in $\R^n$ and $\psi_\lambda=h$
in $B_r$. For $x\in B_r$ with $d_\lambda(x)<b_*$,
\[
  (-\Delta)^{s+\ln}_+\psi_\lambda(x)- (-\Delta)^{s+\ln}_+ h(x)
 =\int_{\R^n}(h(y)-\psi_\lambda(y))K_{s+\ln} ^+(x-y)\,dy\ge0,
 \]
 which implies that
 \[ (-\Delta)^{s+\ln}_+ \psi_\lambda(x)\ge1 .
\]
Set
\[
 M_1=\max\{\|G\|_\infty,b_*^{-s}\|u\|_\infty\},\qquad
 v=u-M_1\psi_\lambda,\qquad w=v^+ .
\]
Since $w=0$ on $B_r^c$ and $|w(x)-w(y)|\le|v(x)-v(y)|$,
$w\in H^{s+\ln}_0(B_r)$. Moreover,
\[
 x\in B_r,\ d_\lambda(x)\ge b_*
 \quad\Longrightarrow\quad M_1\psi_\lambda(x)\ge  {M_1 b_*^s\ge \|u\|_\infty}\ge u(x)
 \quad\Longrightarrow\quad w(x)=0 .
\]
By symmetry and $\psi_\lambda\in C_c^\infty(\R^n)$,
\begin{align*}
 \cE_{s+\ln}^+(\psi_\lambda,w)
 &=\lim_{\delta\downarrow0}\int_{B_r}w(x)
 \int_{|z|>\delta}(\psi_\lambda(x)-\psi_\lambda(x+z))K_{s+\ln}^+(z)\,dz\,dx
\\& =\int_{B_r}w  (-\Delta)^{s+\ln}_+ \psi_\lambda\,dx .
\end{align*}
Indeed,
\[
 \sup_{x\in B_r}\int_{|z|<\delta}
 |\delta_z^2\psi_\lambda(x)|K_{s+\ln}^+(z)\,dz
 \le \|D^2\psi_\lambda\|_{L^\infty(\R^n)}
 \int_{|z|<\delta}|z|^2K_{s+\ln}^+(z)\,dz\longrightarrow0 .
\]
Using $(a-b)(a^+-b^+)\ge|a^+-b^+|^2$, \eqref{exist:Poincare}
and \eqref{exist:positiveweak}, we obtain
\begin{align*}
 A_{s+\ln}(r)\|w\|_2^2
 &\le\cE_{s+\ln}^+(w,w)\le\cE_{s+\ln}^+(v,w)\\
 &=\int_{B_r\cap\{d_\lambda<b_*\}}
       (G-M_1 (-\Delta)^{s+\ln}_+\psi_\lambda)w\,dx
 \le(\|G\|_\infty-M_1)\int_{B_r}w\,dx\le0 .
\end{align*}
Hence $w=0$. By interior continuity, for all $x\in B_r$,
\[
 0\le u(x)\le M_1(r+\lambda-e\cdot x)^s\]
which implies that
\[ u(x)\le M_1\inf_{|e|=1}(r-e\cdot x)^s=M_1(r-|x|)^s
 \quad{\rm as}\ \, \lambda\to0^+.
\]
The zero extension is therefore continuous in $\R^n$.
\end{proof}

\begin{proof}[Proof of Theorem \ref{th 1}] The existence of weak solution and the regularity estimates follow by Proposition~\ref{pr 5.1} and Proposition~\ref{pr 5.2},  respectively.
 \end{proof}

\bigskip
\bigskip
\bigskip

\noindent{{\bf Acknowledgements:} 
This work was supported by the National Natural Science Foundation of China (Nos. 12461041, 12461043, 12661039, 12361043,
 12301252) and by the Jiangxi Provincial Natural Science Foundation (Nos. 20252BAC240158, 20242BAB20003).\medskip

 \noindent{\bf Declaration on AI-assisted tools: } AI-assisted tools were used for exploratory calculations
and drafting. The author takes responsibility for the
mathematical content and references.

}

\end{document}